\documentclass[11pt,reqno]{amsart}
\usepackage{mathtools,amssymb,mathrsfs,hyperref}
\theoremstyle{plain}
\newtheorem{theorem}{Theorem}[section]
\newtheorem{proposition}[theorem]{Proposition}
\newtheorem{corollary}[theorem]{Corollary}
\newtheorem{lemma}[theorem]{Lemma}
\theoremstyle{definition}
\newtheorem{example}[theorem]{Example}
\newtheorem{definition}[theorem]{Definition}

\newenvironment{equivalent}{
\begin{enumerate}}{\end{enumerate}} 
\numberwithin{equation}{section}
\newcommand{\pB}{\mathcal{B}}
\newcommand{\pF}{\mathcal{F}}
\newcommand{\pT}{\mathcal{T}}
\newcommand{\eE}{\mathscr{E}}
\newcommand{\eL}{\mathscr{L}}
\newcommand{\eM}{\mathscr{M}}
\newcommand{\eN}{\mathscr{N}}
\newcommand{\eU}{\mathscr{U}}
\newcommand{\eV}{\mathscr{V}}
\newcommand{\eX}{\mathscr{X}}
\newcommand{\eW}{\mathscr{W}}
\newcommand{\bC}{\mathbb{C}}
\newcommand{\bN}{\mathbb{N}}
\newcommand{\bT}{\mathbb{T}}
\newcommand{\bZ}{\mathbb{Z}}
\DeclareMathOperator{\Span}{span}
\DeclareMathOperator{\Ker}{{\rm ker}}
\DeclareMathOperator{\Image}{{\rm im}}
\DeclareMathOperator{\Tr}{{\rm tr}}
\DeclareMathOperator{\re}{{\rm Re}}
\DeclareMathOperator{\Lat}{Lat}
\begin{document}
\title[Bounded spectral radii and invariant subspaces]{Bounded spectral radii of rank-one perturbations\\
and invariant subspaces}
\author[J. Bra\v{c}i\v{c}]{J. Bra\v{c}i\v{c}}
\address{Faculty of Natural Sciences and Engineering, University of Ljubljana,
A\v{s}ker\v{c}eva c. 12, SI-1000 Ljubljana, Slovenia}
\email{janko.bracic@ntf.uni-lj.si}
\author[R. Drnov\v{s}ek]{R. Drnov\v{s}ek}
\address{Faculty of Mathematics and Physics, University of Ljubljana,
Jadranska 19, SI-1000 Ljubljana, Slovenia and Institute of Mathematics, Physics, and Mechanics,
Jadranska 19, SI-1000 Ljubljana, Slovenia}
\email{roman.drnovsek@fmf.uni-lj.si}
\author[M. Kandi\'{c}]{M. Kandi\'{c}}
\address{Faculty of Mathematics and Physics, University of Ljubljana,
Jadranska 19, SI-1000 Ljubljana, Slovenia and Institute of Mathematics, Physics, and Mechanics,
Jadranska 19, SI-1000 Ljubljana, Slovenia}
\email{marko.kandic@fmf.uni-lj.si}
\author[V. M\"{u}ller]{V. M\"{u}ller}
\address{Institute of Mathematics, Czech Academy of Sciences, \v{Z}itna 25, 115 67 Prague 1, Czech Republic}
\email{muller@math.cas.cz}
\author[A. Peperko]{A. Peperko}
\address{Faculty of Mechanical Engineering, University of Ljubljana,
A\v{s}ker\v{c}eva c. 6, SI-1000 Ljubljana, Slovenia and Institute of Mathematics, Physics, and Mechanics,
Jadranska 19, SI-1000 Ljubljana, Slovenia}
\email{aljosa.peperko@fs.uni-lj.si}
\begin{abstract}
Let $T$ be an operator on a complex Banach space and let $F=x\otimes\xi$ be a rank-one operator. We show that either
$r(T+\alpha F)=r(T)$ for every $\alpha\in\bC$, and then all the spectra $\sigma(T+\alpha F)$ have the same polynomially
convex hull, or $r(T+\alpha F)$ grows exactly like a positive power of $|\alpha|$. The first case occurs if and only if
$\xi$ annihilates the cyclic subspace of $T$ generated by $x$. Consequently, $T$ has a non-trivial invariant subspace if
and only if the spectral radii $r(T+\alpha F)$ remain bounded for some rank-one operator $F$, and boundedness along a
sequence $(\alpha_n)$ with $|\alpha_n|\to\infty$ already suffices. This reformulates the existence of a non-cyclic vector
in spectral terms and extends a theorem of Tcaciuc from quasinilpotent to arbitrary operators. The criterion fails for
perturbations of rank two. For a rank-one $F$, the spectral radius stability set
$K(T,F)=\{\alpha\in\bC;\; r(T+\alpha F)\leq r(T)\}$ is either the whole plane or a compact set with connected complement.
If $T$ is quasinilpotent and $\langle x,\xi\rangle\ne 0$, then $T+\alpha F$ has a non-zero eigenvalue for all
$\alpha\ne 0$ with at most one exception. The exception does not occur if $n\| T^n\|^{1/n}\to0$, and the factor $n$
cannot be replaced by $n^\theta$ with $\theta<1$.
\end{abstract}
%
\maketitle
\section{Introduction} \label{sec:introduction}
The Invariant Subspace Problem asks whether every bounded linear operator acting on an infinite-dimensional
complex Banach space has a non-trivial closed invariant subspace. On suitable non-reflexive spaces, counterexamples were
constructed by Enflo \cite{Enf} and by Read \cite{Read84, Read85}. Recently, a counterexample on the Hilbert space $\ell^2$ was
announced in \cite{Cla}. We refer to the monographs of Radjavi and Rosenthal \cite{RR} and of Chalendar and Partington
\cite{CP, CP2} for an overview.

One line of research is devoted to the behavior of the spectrum of an operator under rank-one perturbations. Tcaciuc
\cite[Theorem 2.3]{Tca1} proved that a quasinilpotent operator $T$ has a non-trivial invariant subspace if and only if there exists a 
rank-one operator $F$ such that $T+\alpha F$ is quasinilpotent for {\em all} $\alpha\in\bC$. He also proved that this happens if and 
only if there exist a rank-one operator $F$ and a number $\alpha\in\bC\setminus\{ 0,1\}$ such that $T+F$ and $T+\alpha F$ are 
quasinilpotent. The proof uses Picard's great theorem, applied to the weak resolvent of $T$ induced by the data defining $F$. This 
function has an isolated singularity at the origin precisely because $\sigma(T)=\{0\}$. The argument is therefore tied to quasinilpotent
operators.

The purpose of this paper is to study how $r(T+\alpha F)$ depends on $\alpha\in\bC$ when $T$ is an arbitrary operator and
$F=x\otimes\xi$ is a rank-one operator. Our main result, Theorem~\ref{thm:main}, is a dichotomy: either $r(T+\alpha F)=r(T)$ for
every $\alpha\in\bC$, or $r(T+\alpha F)\to\infty$ as $|\alpha|\to\infty$. The first alternative occurs if and only if $\xi$
annihilates the cyclic subspace $\eM_x$ generated by $x$. Boundedness along a single sequence $(\alpha_n)$ with
$|\alpha_n|\to\infty$ already forces the first alternative, and Theorem~\ref{thm:stability-set-structure} gives the exact growth
rate in the second one. Consequently, $T$ has a non-trivial invariant subspace if and only if $r(T+\alpha F)$ stays bounded for
some rank-one $F$ (Corollary~\ref{cor:isp}). This extends the first equivalence of Tcaciuc recalled above to arbitrary operators,
but it should be read as a reformulation of the existence of a non-cyclic vector in spectral terms. For every operator $F$,
boundedness of $r(T+\alpha F)$ near infinity forces $\widehat\sigma(T+\alpha F)=\widehat\sigma(T)$ for all $\alpha$. This is a
special case of Aupetit's Liouville spectral theorem \cite[Theorem 3.4.14]{Aup} (Proposition~\ref{prop:liouville}).

The paper is organized as follows. Section~\ref{sec:preliminaries} fixes the notation. In Section~\ref{sec:weak-resolvent} we collect the 
properties of weak resolvents that we need. The two basic facts are Lemmas~\ref{lem:weak-resolvent-vanishing} and 
\ref{lem:eigenvalue-criterion}. Lemma~\ref{lem:weak-resolvent-vanishing} characterizes non-cyclic vectors through the vanishing of 
the weak resolvent outside the spectral disk. Lemma~\ref{lem:eigenvalue-criterion} is a sharpening of \cite[Lemma 2.1]{Tca1}. For a
rank-one operator $F$, it identifies the part of the spectrum of $T+\alpha F$ lying outside $\sigma(T)$. 

Section~\ref{sec:bounded-spectral-radii} contains the main result together with two consequences. The basic 
Lemma~\ref{lem:radius-invariance} is proved under the hypothesis that all products $FT^{n_1}F\cdots FT^{n_k}F$ with $k+1$ factors 
$F$ vanish. For rank-one $F$ this is the condition $FT^nF=0$. For operators of higher rank it is weaker. For a rank-one operator $F$, 
the condition $FT^nF=0$ $(n\geq 0)$ is not merely sufficient but also necessary for the constancy of $\alpha\mapsto r(T+\alpha F)$ 
(Theorem~\ref{thm:main}). Example~\ref{ex:rank-two-failure} shows that this fails already for perturbations of rank two. The two 
consequences are the following. A semigroup of operators is intransitive if and only if a single rank-one operator bounds all the
perturbed spectral radii (Corollary~\ref{cor:semigroup}). The same criterion applied to the commutant characterizes the
existence of non-trivial hyperinvariant subspaces (Corollary~\ref{cor:hyperinvariant}).

In Section~\ref{sec:stability-set} we study the {\em spectral radius stability set} 
$K(T,F)=\{\alpha\in\bC;\; r(T+\alpha F)\leq r(T)\}$. Theorem~\ref{thm:stability-set-structure} shows that, for a rank-one $F$, this set is 
either the whole plane or a compact set with connected complement. The theorem also determines the growth of $r(T+\alpha F)$ in 
the second case. Proposition~\ref{prop:outside-K-eigenvalue} shows that for $\alpha$ outside the stability set the operator 
$T+\alpha F$ has an eigenvalue of modulus larger than $r(T)$, with a one-dimensional eigenspace and with a spectral projection of 
finite rank.

Section~\ref{sec:quasinilpotent} is devoted to quasinilpotent operators. Theorem~\ref{thm:quasinilpotent-trichotomy} is a variant of 
the trichotomy of \cite[Proposition 2.4]{Tca1} in the language of stability sets, with a direct proof that avoids the stability of the 
essential spectrum. Theorem~\ref{thm:fast-decay} describes the two-point case of the trichotomy for operators with
$\limsup_n n\| T^n\|^{1/n}<\infty$. It occurs exactly when the entire function $\sum_{n\geq0}\langle T^nx,\xi\rangle z^{n+1}$ is
of the form $\beta\,(1-e^{\gamma z})$, and it cannot occur if $n\| T^n\|^{1/n}\to0$. Example~\ref{ex:sharp-exponent} shows that the
factor $n$ cannot be replaced by $n^\theta$ with $\theta<1$. This bears on \cite[Question 1]{Tca1}, as explained at the end of 
Section~\ref{sec:quasinilpotent}. For a quasinilpotent $T$ and $F=x\otimes\xi$ with $\langle x,\xi\rangle\ne 0$, the trichotomy shows 
that $T+\alpha F$ has a non-zero eigenvalue for all $\alpha\ne 0$ with at most one exception 
(Corollary~\ref{cor:small-perturbation-hyperinvariant}). Proposition~\ref{prop:eigenvalue-count} and 
Corollary~\ref{cor:finite-spectrum} complement \cite[Proposition 2.4 and Theorem 2.3]{Tca1} on the number of non-zero eigenvalues 
of $T+\alpha F$.

Section~\ref{sec:perturbation-higher-rank} discusses perturbations of finite rank and invariant half-spaces,
and relates our criterion to the quantitative results of \cite{Tca2}. For an operator $F$ of finite rank, $K(T,F)=\bC$ if and only if a certain 
matrix-valued function built from the resolvent of $T$ is nilpotent (Proposition~\ref{prop:finite-rank-nilpotent}). For perturbations of 
rank two, the criterion of Corollary~\ref{cor:isp} fails. On an infinite-dimensional space, unless $T$ is a scalar plus an operator of rank at 
most one, there exists a square-zero operator of rank two along which the whole pencil is similar to $T$ 
(Proposition~\ref{prop:rank-two-similarity}). The rank condition is also necessary.
Bounded spectral radii along a direction of rank two therefore carry no information about invariant subspaces. The functionals $\xi$ 
with $K(T,x\otimes\xi)=\bC$ form the annihilator $\Xi_x$ of the cyclic subspace generated by $x$. In these terms we characterize the 
existence of invariant half-spaces (Proposition~\ref{prop:half-space-characterisation}).

\section{Preliminaries} \label{sec:preliminaries}
Throughout the paper, $\eX$ denotes a complex Banach space of dimension at least $2$. By a subspace of $\eX$ we mean a closed 
linear subspace. The subspaces $\{0\}$ and $\eX$ are said to be trivial. For a non-empty subset $\eU\subseteq \eX$, let $\bigvee \eU$ 
denote the closed linear subspace spanned by vectors in $\eU$.

The dual of $\eX$ is denoted by $\eX^*$. The pairing between $\eX$ and $\eX^*$ is given by $\langle x,\xi\rangle=\xi(x)$, where 
$x\in\eX$ and $\xi\in\eX^*$ are arbitrary. For a non-empty subset $\eU\subseteq\eX$, let 
$\eU^\perp=\{\xi\in\eX^*;\;\langle x,\xi\rangle=0\;\text{for all}\; x\in\eU\}$, the annihilator of $\eU$. It is a weak$^*$-closed subspace 
of $\eX^*$.

By $\pB(\eX)$ we denote the Banach algebra of all operators on $\eX$. The identity operator is denoted by $I$. The 
kernel and the range of $T\in\pB(\eX)$ are written $\Ker(T)$ and $\Image(T)$. For a functional $\xi\in\eX^*$ we also 
write $\Ker(\xi)=\{x\in\eX;\;\langle x,\xi\rangle=0\}$. Let $\rho(T)=\{\lambda\in \bC;\; \lambda I-T\;\text{is invertible}\}$ be the resolvent 
set of $T$. Its complement $\sigma(T)=\bC\setminus\rho(T)$ is the spectrum of $T$. Recall that $\sigma(T)$ is a non-empty
compact subset of $\bC$.

The spectral radius of $T$ is $r(T)=\max\{|\lambda|;\; \lambda\in \sigma(T)\}$. It is well known that the spectral radius formula
$r(T)=\lim\limits_{n\to\infty}\| T^n\|^{1/n}=\inf\limits_{n\in\bN}\| T^n\|^{1/n}$ holds. An operator $T$ is quasinilpotent if 
$\sigma(T)=\{0\}$, that is, if $r(T)=0$.

The resolvent function of $T$ is an analytic operator-valued function on $\rho(T)$ given by $R_T(\lambda)=(\lambda I-T)^{-1}$. Notice 
that the Neumann series of the resolvent is
\begin{equation} \label{eq:neumann-series}
R_T(\lambda)=\sum_{n=0}^{\infty}\frac{T^n}{\lambda^{n+1}}\qquad (\lambda\in\Omega(T)),
\end{equation}
where $\Omega(T)=\{\lambda\in\bC;\; |\lambda|>r(T)\}$. Clearly, $\Omega(T)$ is a connected open subset of the unbounded 
component of $\rho(T)$. Most of our arguments take place in $\Omega(T)$. See \cite{Mul} for details about spectral theory of linear 
operators.

If $x\in\eX$ and $\xi\in\eX^*$, then $x\otimes\xi$ is an operator on $\eX$ given by $(x\otimes\xi)y=\langle y,\xi\rangle x$ for 
$y\in\eX$. If $x\ne 0$ and $\xi\ne 0$, then $x\otimes\xi$ is a rank-one operator. We shall use the elementary facts that 
$(x\otimes\xi)^2=\langle x,\xi\rangle\, x\otimes\xi$, that $T(x\otimes\xi)=(Tx)\otimes\xi$ and $(x\otimes\xi)T=x\otimes(T^*\xi)$ for 
$T\in\pB(\eX)$. The operator $I-x\otimes\xi$ is invertible if and only if  $\langle x,\xi\rangle\ne 1$, in which case 
$(I-x\otimes\xi)^{-1}=I+\frac{1}{1-\langle x,\xi\rangle}\, x\otimes\xi$.

A subspace $\eM\subseteq\eX$ is invariant for an operator $T\in\pB(\eX)$ if $T\eM\subseteq\eM$. For instance, if $x\in\eX$, then the 
subspace $\bigvee\{ T^n x;\; n\geq 0\}$ is invariant for $T$. It is called the cyclic subspace of $T$ generated by $x$, and we will usually 
denote it by $\eM_x$. A vector $x\in\eX$ is cyclic for $T$ if $\eM_x=\eX$, and it is non-cyclic if $\eM_x$ is a proper subspace of $\eX$. 
If $\eX$ is infinite-dimensional, a subspace of $\eX$ which is both infinite-dimensional and of infinite codimension is called a 
half-space.

If $\pT\subseteq\pB(\eX)$ is a non-empty set of operators, then a subspace $\eM\subseteq\eX$ is invariant for $\pT$ 
if it is invariant for every operator in $\pT$. The family $\Lat(\pT)$ of all invariant subspaces for $\pT$ is a subspace 
lattice, which means that it contains the trivial subspaces and is closed under forming arbitrary intersections and closed linear 
spans. That is, for any family $\pF\subseteq \Lat(\pT)$, the meet $\bigwedge_{\eM\in\pF}\eM$ and the join
$\bigvee_{\eM\in\pF}\eM$ are in $\Lat(\pT)$. Here, we use the conventions that $\bigwedge \emptyset=\eX$ and 
$\bigvee\emptyset=\{0\}$. If $\Lat(\pT)$ contains a non-trivial subspace, then $\pT$ is said to be intransitive.

The commutant of an operator $T\in \pB(\eX)$ is the unital strongly closed subalgebra
$(T)'=\{ A\in \pB(\eX);\; AT=TA\}$ of $\pB(\eX)$. A subspace $\eM$ is hyperinvariant for $T$ if it is in the lattice 
$\Lat\bigl((T)'\bigr)$.

For a compact set $K\subseteq\bC$, let 
$\widehat K=\bigl\{ z\in\bC;\; |p(z)|\leq\max_{\zeta\in K}|p(\zeta)|\ \text{for every polynomial}\ p\bigr\}$
be its polynomially convex hull. It is the union of $K$ and the bounded components of $\bC\setminus K$. In particular, 
$\partial\widehat K\subseteq K$. We write $\widehat\sigma(T)$ for the polynomially convex hull of $\sigma(T)$. Its complement 
$\bC\setminus\widehat\sigma(T)$ is the unbounded component of $\rho(T)$.

\section{Weak resolvents and non-cyclic vectors} \label{sec:weak-resolvent}
Let $T\in\pB(\eX)$. For a vector $x\in\eX$ and a functional $\xi\in\eX^*$, a weak resolvent of $T$ induced by $x$ and 
$\xi$ is the analytic function on $\rho(T)$ given by $w_{T,x,\xi}(\lambda)=\langle R_T(\lambda)x,\xi\rangle$ for $\lambda\in\rho(T)$. 
By \eqref{eq:neumann-series},
\begin{equation} \label{eq:weak-resolvent-series}
w_{T,x,\xi}(\lambda)=\sum_{n=0}^{\infty}\frac{\langle T^n x,\xi\rangle}{\lambda^{n+1}}\qquad (\lambda\in\Omega(T)),
\end{equation}
the series being absolutely convergent there. In particular $w_{T,x,\xi}(\lambda)\to 0$ as $|\lambda|\to \infty$. Weak resolvents have 
been introduced and studied in \cite{NRR, FNRR}. See \cite[Corollary 3.5]{FNRR} for a comparison of spectral radii in terms of weak 
resolvents. If $T$, $x$, and $\xi$ are clear from the context, then we abbreviate $w_{T,x,\xi}(\lambda)$ to $w(\lambda)$.

It should be stressed that $\rho(T)$ need not be connected, and that \eqref{eq:weak-resolvent-series} is available only on $\Omega(T)$. 
Vanishing of a weak resolvent on $\Omega(T)$ does {\em not} imply its vanishing on all of $\rho(T)$. For instance, let $B$ be the 
bilateral shift on $\ell^2(\bZ)$, $Be_n=e_{n+1}$, where $(e_n)_{n\in\bZ}$ is the standard basis and $(e_n^*)_{n\in\bZ}$ are the 
corresponding coordinate functionals. If $\eM$ is the invariant subspace spanned by $\{ e_n;\; n\geq 0\}$, $x=e_0$ and 
$\xi=e_{-1}^*\in \eM^\perp$, then $w_{B,x,\xi}(\lambda)=0$ for $|\lambda|>1$, whereas 
$R_B(\lambda)=-\sum_{n\geq 0}\lambda^nB^{-n-1}$ gives $w_{B,x,\xi}(\lambda)=-1$ for $|\lambda|<1$. For this reason, all the 
statements below are formulated on $\Omega(T)$. The following lemma is the basic dictionary. The equivalence of (a) and (d), together 
with the invariant subspace it produces, is already stated in the opening remarks of \cite[Section 5]{NRR}, and \cite[Theorem 5.2]{NRR} 
is a stronger result of the same kind.

\begin{lemma} \label{lem:weak-resolvent-vanishing}
Let $T\in\pB(\eX)$ and let $x\in\eX$, $\xi\in\eX^*$ be non-zero. Denote $w=w_{T,x,\xi}$ and let
$\eM_x=\bigvee\{ T^n x;\; n\geq 0\}$ be the cyclic subspace of $T$ generated by $x$. Then the following assertions are equivalent:
\begin{equivalent}
\item $\langle T^n x,\xi\rangle=0$ for all $n\geq 0$;
\item $w(\lambda)=0$ for every $\lambda\in\Omega(T)$;
\item the zeros of $w$ in $\Omega(T)$ have an accumulation point in $\Omega(T)$;
\item $\eM_x\subseteq\Ker(\xi)$.
\end{equivalent}
If these assertions hold, then $\eM_x$ is a non-trivial invariant subspace for $T$. Consequently, $T$ has a non-trivial invariant subspace 
if and only if there exist non-zero $x\in\eX$ and $\xi\in\eX^*$ such that $w_{T,x,\xi}$ vanishes on $\Omega(T)$.
\end{lemma}

\begin{proof}
The implication (a)$\Rightarrow$(b) is immediate from \eqref{eq:weak-resolvent-series}, and (b)$\Rightarrow$(c) 
is trivial as $\Omega(T)$ is a non-empty open set. Assume (c). The set $\Omega(T)$ is open and connected, and
$w$ is analytic on it. Therefore the identity theorem gives $w\equiv 0$ on $\Omega(T)$, that is, (b) holds. Assume (b). 
By \eqref{eq:weak-resolvent-series}, the function $z\mapsto \sum_{n\geq 0}\langle T^n x,\xi\rangle z^{n+1}$ 
vanishes identically on the disk $\{ z\in\bC;\; |z|<1/r(T)\}$ (on $\bC$ if $r(T)=0$), and the uniqueness of the 
coefficients of a power series yields (a). Items (a) and (d) are equivalent because $\xi$ is linear and continuous and $\eM_x$ is the 
closed linear span of the vectors $T^nx$, $n\geq 0$.

Assume that (a)--(d) hold. Then $0\ne x\in\eM_x$, which gives $\eM_x\ne \{0\}$. On the other hand, 
$\eM_x\subseteq\Ker(\xi)\ne\eX$ implies $\eM_x\ne\eX$. Since $\eM_x$ is a cyclic subspace, it is invariant
for $T$. Hence it is a non-trivial invariant subspace.

For the last assertion, one implication has just been proved. To prove the opposite implication, let $\eM\subseteq\eX$ be a non-trivial 
invariant subspace for $T$. Choose $0\ne x\in\eM$. Since $\eM$ is a proper subspace, the Hahn--Banach theorem 
provides $0\ne\xi\in\eM^\perp$. Then $T^nx\in\eM$ and therefore $\langle T^n x,\xi\rangle=0$ for all $n\geq 0$, 
that is, (a) holds. Since (a) is equivalent to (b), $w_{T,x,\xi}$ vanishes on $\Omega(T)$.
\end{proof}

The next lemma is a sharpening of \cite[Lemma 2.1]{Tca1}. Item (i) is the form in which it was used in \cite{Tca1}. However, items (ii) and 
(iii) will be more convenient for us.

\begin{lemma} \label{lem:eigenvalue-criterion}
Let $T\in\pB(\eX)$ and let $x\in\eX$, $\xi\in\eX^*$ be non-zero. Denote $F=x\otimes\xi$ and $w=w_{T,x,\xi}$. Let $\lambda\in\rho(T)$ 
and $\alpha\in\bC$ be arbitrary. Then:
\begin{enumerate}
\item $\bigl(w(\lambda)T+F\bigr)R_T(\lambda)x=\lambda w(\lambda) R_T(\lambda)x$. In particular, 
$\lambda w(\lambda)$ is an eigenvalue of $w(\lambda)T+F$ and $R_T(\lambda)x$ is a corresponding eigenvector.
\item $(T+\alpha F)R_T(\lambda)x=\lambda R_T(\lambda)x$ if and only if $\alpha w(\lambda)=1$.
\item $\lambda\in\sigma(T+\alpha F)$ if and only if $\alpha w(\lambda)=1$.
\end{enumerate}
\end{lemma}

\begin{proof}
Note first that $R_T(\lambda)x\ne 0$. Moreover, $F R_T(\lambda)x=\langle R_T(\lambda)x,\xi\rangle x=w(\lambda)x$,
and $TR_T(\lambda)x=\lambda R_T(\lambda)x-x$ because $(T-\lambda I)R_T(\lambda)=-I$.

(i) By the two identities just recorded, we have
$$\bigl(w(\lambda)T+F\bigr)R_T(\lambda)x=
w(\lambda)\bigl(\lambda R_T(\lambda)x-x\bigr)+w(\lambda)x=\lambda w(\lambda)R_T(\lambda)x.$$
Thus, $\lambda w(\lambda)$ is an eigenvalue of $w(\lambda)T+F$ and $R_T(\lambda)x$ is a corresponding eigenvector.

(ii) Similarly,
$$(T+\alpha F)R_T(\lambda)x=\lambda R_T(\lambda)x-x+\alpha w(\lambda)x=
\lambda R_T(\lambda)x+\bigl(\alpha w(\lambda)-1\bigr)x.$$ Since $x\ne 0$, the equality
$(T+\alpha F)R_T(\lambda)x=\lambda R_T(\lambda)x$ holds if and only if $\alpha w(\lambda)=1$.

(iii) Since $\lambda\in\rho(T)$, we may write 
$\lambda I-T-\alpha F=(\lambda I-T)\bigl( I-\alpha R_T(\lambda)x\otimes\xi\bigr)$. 
Hence $\lambda I-T-\alpha F$ is invertible if and only if $I-\bigl(\alpha R_T(\lambda)x\bigr)\otimes\xi$ is invertible, 
that is, if and only if $\langle\alpha R_T(\lambda)x,\xi\rangle=\alpha w(\lambda)\ne 1$.
\end{proof}

Item (iii) determines the part of $\sigma(T+\alpha F)$ that lies outside the closed disk of radius $r(T)$:
$$\sigma(T+\alpha F)\cap\Omega(T)=\{\lambda\in\Omega(T);\; w(\lambda)=1/\alpha\} \qquad (\alpha\ne 0).$$
Of course, $\sigma(T+\alpha F)\cap\Omega(T)=\emptyset$ for $\alpha=0$.

\section{Bounded spectral radii of rank-one perturbations} \label{sec:bounded-spectral-radii}

A part of Tcaciuc's theorem \cite[Theorem 2.3]{Tca1} says that a quasinilpotent operator $T$ has a non-trivial invariant subspace if and 
only if there exists a rank-one operator $F$ such that $T+\alpha F$ is quasinilpotent for all $\alpha\in\bC$. In this section we prove 
Corollary~\ref{cor:isp}, which extends this equivalence to arbitrary operators. We begin with a technical lemma which produces 
perturbations that do not change the spectral radius at all, nor even the polynomially convex hull of the spectrum.

\begin{lemma} \label{lem:radius-invariance}
Let $T, F\in \pB(\eX)$ and let $k\geq1$. If
\begin{equation} \label{eq:nilpotent-ideal}
FT^{n_1}FT^{n_2}F\cdots FT^{n_k}F=0\qquad(n_1,\ldots,n_k\geq0),
\end{equation}
then 
$$r\bigl(p(T+\alpha F)\bigr)=r\bigl(p(T)\bigr)\qquad\text{for every polynomial}\; p\in\bC[z]\;\text{and all}\;\alpha\in\bC.$$
In particular, $r(T+\alpha F)=r(T)$ and $\widehat\sigma(T+\alpha F)=\widehat\sigma(T)$ for every $\alpha\in\bC$.
\end{lemma}

\begin{proof}
Note first that \eqref{eq:nilpotent-ideal} implies that every product of factors $T$ and $F$ which contains at least
$k+1$ factors $F$ vanishes. Indeed, such a product contains a subproduct of the form $FT^{n_1}F\cdots FT^{n_k}F$.

We claim that $r(T+F)\leq r(T)$ for every pair $T,F$ which satisfies \eqref{eq:nilpotent-ideal}. Let $\varepsilon>0$
and put $s=r(T)+\varepsilon$. There exists a constant $C\geq1$ such that $\|T^n\|\leq Cs^n$ for all $n\geq0$. The power
$(T+F)^n$ is the sum of the $2^n$ products of $n$ factors, each of which is $T$ or $F$. By the observation above, only the
products with at most $k$ factors $F$ remain. For $j\leq k$, the number of products with exactly $j$ factors $F$ is $\binom{n}{j}$. 
Each of them has the form $T^{m_0}FT^{m_1}F\cdots FT^{m_j}$ with $m_0+\cdots+m_j=n-j$, and its norm is at most 
$C^{j+1}\|F\|^js^{n-j}$. Since $\binom{n}{j}\leq n^j$, we obtain
$$\|(T+F)^n\|\leq\sum_{j=0}^{k}C\Bigl(\frac{nC\|F\|}s\Bigr)^{j}s^{n}
\leq (k+1)\,C\,\max\Bigl\{1,\frac{nC\|F\|}s\Bigr\}^{k}s^{n}\qquad(n\geq1).$$
Taking the $n$-th root and letting $n\to\infty$ we get $r(T+F)\leq s=r(T)+\varepsilon$. Since $\varepsilon>0$ was
arbitrary, the claim follows.

Let $\alpha\in\bC$ and $A=T+\alpha F$. The pair $T,\alpha F$ satisfies \eqref{eq:nilpotent-ideal}. The pair
$A,-\alpha F$ satisfies it as well, because every product $FA^{n_1}F\cdots FA^{n_k}F$ is a sum of products of factors $T$
and $F$ with at least $k+1$ factors $F$. By the claim, $r(A)\leq r(T)$ and $r(T)=r(A-\alpha F)\leq r(A)$.

Now let $p(z)=\sum_{i=0}^m\beta_iz^i$ be a polynomial and put
$G=p(A)-p(T)=\sum_{i=1}^m\beta_i\bigl(A^i-T^i\bigr)$. Every $A^i-T^i$ is a sum of products of factors $T$ and $F$ with at
least one factor $F$. Hence every product $Gp(T)^{n_1}G\cdots Gp(T)^{n_k}G$ is a sum of products of factors $T$ and $F$
with at least $k+1$ factors $F$, and it vanishes. Thus the pair $p(T),G$ satisfies \eqref{eq:nilpotent-ideal}, and the
previous paragraph gives $r(p(A))=r(p(T)+G)=r(p(T))$. By the spectral mapping theorem, $r(p(B))=\max_{\sigma(B)}|p|$ for every
operator $B$. Hence $\max\{|p(z)|; z\in\sigma(A)\}=\max\{|p(z)|; z\in\sigma(T)\}$ for every polynomial $p$. The
definition of the polynomially convex hull gives $\widehat\sigma(A)=\widehat\sigma(T)$.
\end{proof}

For a rank-one operator $F=x\otimes\xi$ the hypothesis of Lemma~\ref{lem:radius-invariance} does not
depend on $k$. Indeed, $FT^{n_1}F\cdots FT^{n_k}F=\langle T^{n_1}x,\xi\rangle\cdots\langle T^{n_k}x,\xi\rangle\,F$, and
the choice $n_1=\cdots=n_k=n$ shows that \eqref{eq:nilpotent-ideal} holds for some $k$ if and only if $FT^nF=0$ for
all $n\geq0$. For operators of higher rank the hypothesis becomes weaker as $k$ grows. The operator of
Example~\ref{ex:rank-two-failure} satisfies it with $k=2$, but not with $k=1$.

The spectrum itself need not be preserved, even though its polynomially convex hull is. Both spectra lie in
$\widehat\sigma(T)$ and contain its boundary. The next example shows this.

\begin{example} \label{ex:holes}
Let $B$ be the bilateral shift on $\ell^2(\bZ)$, $Be_n=e_{n+1}$, as in Section~\ref{sec:weak-resolvent}, and let
$F=e_0\otimes(e_{-1}^*+e_{-2}^*)$. Then $FB^nF=\langle e_n,e_{-1}^*+e_{-2}^*\rangle F=0$ for all $n\geq 0$. Let 
$w=w_{B,e_0,e_{-1}^*+e_{-2}^*}$. For $|\lambda|>1$ we have $w(\lambda)=0$, and for $|\lambda|<1$ we have
$R_B(\lambda)=-\sum_{n\geq 0}\lambda^nB^{-n-1}$ which gives $w(\lambda)=-(1+\lambda)$. By
Lemma~\ref{lem:eigenvalue-criterion}~(iii), a point $\lambda$ with $|\lambda|\ne 1$ lies in $\sigma(B-2F)$ if
and only if $-2w(\lambda)=1$, that is, if and only if $\lambda=-1/2$. On the other hand,
$\widehat\sigma(B-2F)=\widehat\sigma(B)$ is the closed unit disk, and its boundary $\bT$ lies in
$\sigma(B-2F)$. Hence $\sigma(B-2F)=\bT\cup\{-1/2\}$, whereas $\sigma(B)=\bT$. In particular, $B-2F$ is not similar to $B$.
A related example is given in \cite[Remark~1 after Theorem~3.4.14]{Aup}. There the operator $A=B-e_0\otimes e_{-1}^*$ is
perturbed by the rank-one operator $G=e_0\otimes e_{-1}^*$. The spectrum of $A$ is the closed unit disk, whereas
$\sigma(A+\alpha G)=\bT$ for every $\alpha\ne0$. Note that $GA^nG=\langle A^ne_0,e_{-1}^*\rangle G=0$ for all $n\geq0$. In this case, the perturbation removes the whole interior of the spectrum.
Similarity can fail even when the spectrum is preserved. If $F\ne0$ and $F^2=0$, then $I$ and $F$ satisfy
\eqref{eq:nilpotent-ideal} with $k=1$, and $\sigma(I+F)=\sigma(I)=\{1\}$, but $I+F$ is not similar to $I$.\qed
\end{example}

Boundedness of the spectral radii already forces their constancy, for an arbitrary operator $F$. The reason is
subharmonicity. If $\alpha\mapsto A(\alpha)$ is an entire function with values in $\pB(\eX)$, then
$\alpha\mapsto r\bigl(A(\alpha)\bigr)$ is subharmonic on $\bC$ by Vesentini's theorem \cite{Ves}, see also \cite[Theorem 3.4.7]{Aup}. 
A subharmonic function on $\bC$ which is bounded above is constant, by Liouville's theorem for subharmonic functions 
\cite[Theorem A.1.11]{Aup}. The next proposition is a special case of Aupetit's Liouville spectral theorem
\cite[Theorem 3.4.14]{Aup}. It says that if $\alpha\mapsto A(\alpha)$ is an entire function with values in a Banach algebra and all
the spectra $\sigma\bigl(A(\alpha)\bigr)$ lie in a fixed bounded set, then the polynomially convex hull of
$\sigma\bigl(A(\alpha)\bigr)$ does not depend on $\alpha$. For the convenience of the reader, we include a short proof in our
setting, which differs from the proof in \cite{Aup}.

\begin{proposition}[{cf.\ \cite[Theorem 3.4.14]{Aup}}] \label{prop:liouville}
Let $T,F\in\pB(\eX)$. The following assertions are equivalent:
\begin{equivalent}
\item $\widehat\sigma(T+\alpha F)=\widehat\sigma(T)$ for every $\alpha\in\bC$;
\item $r(T+\alpha F)=r(T)$ for every $\alpha\in\bC$;
\item $\sup_{\alpha\in\bC}r(T+\alpha F)<\infty$;
\item $\sup_{|\alpha|>R}r(T+\alpha F)<\infty$ for some $R>0$.
\end{equivalent}
In this case $r\bigl(p(T+\alpha F)\bigr)=r\bigl(p(T)\bigr)$ for every polynomial $p$ and every $\alpha\in\bC$.
\end{proposition}

\begin{proof}
(a)$\Rightarrow$(b) For every $B\in\pB(\eX)$ we have $r(B)=\max_{\sigma(B)}|z|=\max_{\widehat\sigma(B)}|z|$. The
implications (b)$\Rightarrow$(c)$\Rightarrow$(d) are obvious.

(d)$\Rightarrow$(a) If $|\alpha|\leq R$, then $r(T+\alpha F)\leq\|T\|+R\|F\|$. Hence (d) implies that
$c=\sup_{\alpha\in\bC}r(T+\alpha F)$ is finite, and $\sigma(T+\alpha F)$ lies in the closed disk with center $0$ and
radius $c$ for every $\alpha$. Let $p$ be a polynomial. The operator-valued function $\alpha\mapsto p(T+\alpha F)$ is a
polynomial in $\alpha$, hence entire, and $u(\alpha)=r\bigl(p(T+\alpha F)\bigr)$ is subharmonic on $\bC$. By the
spectral mapping theorem,
$$u(\alpha)=\max\{|p(\lambda)|;\ \lambda\in\sigma(T+\alpha F)\}\leq\max\{|p(z)|;\ |z|\leq c\}\qquad(\alpha\in\bC).$$
Hence $u$ is constant, that is, $\max\{|p(\lambda)|;\; \lambda\in \sigma(T+\alpha F)\}=\max\{|p(z)|;\; z\in \sigma(T)\}$ for every 
$\alpha\in\bC$. Since this holds for every polynomial $p$, the definition of the polynomially convex hull gives (a). The constancy
of $u$ gives $r\bigl(p(T+\alpha F)\bigr)=u(\alpha)=u(0)=r\bigl(p(T)\bigr)$ for every $\alpha\in\bC$. Since the four
assertions are equivalent, this proves the last assertion.
\end{proof}

In Lemma~\ref{lem:radius-invariance} and Proposition~\ref{prop:liouville}, polynomials may be replaced by functions 
$f(z)=\sum_{n\geq0}a_nz^n$ whose radius of convergence is larger than $r(T)$, in particular by entire functions. Indeed, 
$\widehat\sigma(T+\alpha F)=\widehat\sigma(T)$ lies in the closed disk of radius $r(T)$. By the
spectral mapping theorem and the maximum principle, 
$r\bigl(f(B)\bigr)=\max\{|f(z)|; z\in\sigma(B)\}=\max\{|f(z)|; z\in\widehat\sigma(B)\}$ for $B=T+\alpha F$ and for $B=T$. Hence
$r\bigl(f(T+\alpha F)\bigr)=r\bigl(f(T)\bigr)$ for every $\alpha\in\bC$.

Thus, for every operator $F$, either $\widehat\sigma(T+\alpha F)=\widehat\sigma(T)$ for all $\alpha\in\bC$, or the
spectral radii $r(T+\alpha F)$ are unbounded on every set $\{\alpha\in\bC;\;|\alpha|>R\}$. For rank-one operators $F$ they even
tend to infinity, by Theorem~\ref{thm:main} below.

Recall that Tcaciuc's theorem \cite[Theorem 2.3]{Tca1} assumes that $T$ is quasinilpotent, and that its
condition is the constancy of the mapping $\alpha\mapsto r(T+\alpha F)$. In the following theorem $T$ is an arbitrary
operator and the rank-one operator $x\otimes\xi$ is fixed. Much weaker conditions replace the constancy conditions. The weakest 
one is boundedness of the spectral radii along a single unbounded sequence.

\begin{theorem} \label{thm:main}
Let $T\in\pB(\eX)$, let $x\in\eX$ and $\xi\in\eX^*$ be non-zero, and put $F=x\otimes\xi$. The following assertions are
equivalent:
\begin{equivalent}
\item $\langle T^nx,\xi\rangle=0$ for all $n\geq0$, that is, $\xi$ annihilates the cyclic subspace $\eM_x=\bigvee\{ T^nx;\; n\geq 0\}$;
\item $\widehat\sigma(T+\alpha F)=\widehat\sigma(T)$ for all $\alpha\in\bC$;
\item $r(T+\alpha F)\leq r(T)$ for all $\alpha\in\bC$;
\item $\sup_{\alpha\in\bC}r(T+\alpha F)<\infty$;
\item $\sup_{|\alpha|>R}r(T+\alpha F)<\infty$ for some $R>0$;
\item $\liminf\limits_{|\alpha|\to\infty}r(T+\alpha F)<\infty$, that is, the numbers $r(T+\alpha_nF)$ are bounded for some
sequence $(\alpha_n)_{n\in\bN}$ with $|\alpha_n|\to\infty$.
\end{equivalent}
If these assertions hold, then $\eM_x$ is a non-trivial invariant subspace for $T$. If they fail, then
$\lim\limits_{|\alpha|\to\infty}r(T+\alpha F)=\infty$.
\end{theorem}

\begin{proof}
Since $FT^nF=\langle T^nx,\xi\rangle F$, assertion (a) says that $FT^nF=0$ for all $n\geq0$. Hence (a) implies (b),
by Lemma~\ref{lem:radius-invariance}. The implication (b)$\Rightarrow$(c) holds because $r(B)=\max\{|z|;\;z\in\widehat\sigma(B)\}$ 
for every operator $B$, and the implications (c)$\Rightarrow$(d)$\Rightarrow$(e)$\Rightarrow$(f) are obvious.

Assume now that (a) fails. We show that $r(T+\alpha F)\to\infty$ as $|\alpha|\to\infty$. This proves the implication
(f)$\Rightarrow$(a) and the last assertion. Put $w=w_{T,x,\xi}$ and
$$\varphi(z)=\sum_{n=0}^{\infty}\langle T^n x,\xi\rangle z^{n+1}\qquad\bigl(|z|<1/r(T)\bigr),$$
with $1/r(T)=\infty$ if $r(T)=0$. By \eqref{eq:weak-resolvent-series}, $\varphi(z)=w(1/z)$ for $z\ne0$, and $\varphi(0)=0$. Since (a) fails, 
some coefficient of $\varphi$ is non-zero. Hence the analytic function $\varphi$ is not constant. Let $\delta>0$ be such that 
$\delta<1/r(T)$. By the open mapping theorem, the set $\varphi\bigl(\{z\in\bC;\; |z|<\delta\}\bigr)$ is an open neighborhood 
of $0$. Hence it contains a disk $\{z\in\bC;\; |z|<\eta\}$ for some $\eta>0$. Let $|\alpha|>1/\eta$. Then $1/\alpha=\varphi(z)$ for some 
$z$ with $|z|<\delta$, and $z\ne0$ because $\varphi(0)=0$. Put $\lambda=1/z$. Then $|\lambda|>1/\delta>r(T)$ and
$w(\lambda)=1/\alpha$. By Lemma~\ref{lem:eigenvalue-criterion}~(iii), $\lambda\in\sigma(T+\alpha F)$. Hence
$r(T+\alpha F)>1/\delta$ whenever $|\alpha|>1/\eta$. Since $\delta$ was arbitrary, the limit follows.

If (a) holds, then $\eM_x\subseteq\Ker(\xi)$, and Lemma~\ref{lem:weak-resolvent-vanishing} shows that $\eM_x$ is a non-trivial 
invariant subspace for $T$.
\end{proof}

The theorem gives the following criterion for the existence of invariant subspaces. It extends a part of \cite[Theorem 2.3]{Tca1} to 
arbitrary operators.

\begin{corollary} \label{cor:isp}
For an operator $T\in \pB(\eX)$, the following assertions are equivalent:
\begin{equivalent}
\item $T$ has a non-trivial invariant subspace;
\item there exists a rank-one operator $F$ such that $\widehat\sigma(T+\alpha F)=\widehat\sigma(T)$ for all $\alpha\in\bC$;
\item there exist a rank-one operator $F$ and $R>0$ such that $\sup_{|\alpha|>R}r(T+\alpha F)<\infty$;
\item there exist a rank-one operator $F$ and a sequence $(\alpha_n)_{n\in\bN}$ with $|\alpha_n|\to\infty$ such that the
sequence $\bigl(r(T+\alpha_nF)\bigr)_{n\in\bN}$ is bounded.
\end{equivalent}
More precisely, if $\eM$ is a non-trivial invariant subspace for $T$, then every operator $F=x\otimes\xi$ with non-zero
$x\in\eM$ and $\xi\in\eM^\perp$ satisfies (b). If $F=x\otimes\xi$ satisfies (d), then $\eM_x$ is a non-trivial
invariant subspace for $T$ which is annihilated by $\xi$.
\end{corollary}

\begin{proof}
Let $\eM$ be a non-trivial invariant subspace for $T$. Non-zero vectors $x\in\eM$ and $\xi\in\eM^\perp$ exist, the latter
by the Hahn--Banach theorem. Since $T^nx\in\eM$, we have $\langle T^nx,\xi\rangle=0$ for all $n\geq0$, and
Theorem~\ref{thm:main} gives (b) for $F=x\otimes\xi$. The implications (b)$\Rightarrow$(c)$\Rightarrow$(d) are
obvious. If $F=x\otimes\xi$ satisfies (d), then assertion (f) of Theorem~\ref{thm:main} holds, and $\eM_x$ is a
non-trivial invariant subspace for $T$ annihilated by $\xi$.
\end{proof}

By Theorem~\ref{thm:main}, for a rank-one operator $F=x\otimes\xi$, only two possibilities occur. Either
$r(T+\alpha F)=r(T)$ for every $\alpha\in\bC$, or $r(T+\alpha F)\to\infty$ as $|\alpha|\to\infty$.
Theorem~\ref{thm:stability-set-structure} below shows that in the second case $r(T+\alpha F)$ grows like
$\bigl(|\langle T^mx,\xi\rangle|\,|\alpha|\bigr)^{1/(m+1)}$, where $m$ is the least $n\geq0$ with $\langle T^nx,\xi\rangle\ne0$.

Assertion (a) of Theorem~\ref{thm:main} says that $FT^nF=0$ for all $n\geq0$. By the remark after
Lemma~\ref{lem:radius-invariance}, it may be replaced by \eqref{eq:nilpotent-ideal} for any fixed $k\geq1$. The
equivalence of (b)--(e) holds for every operator $F$, by Proposition~\ref{prop:liouville}. The equivalence with (a),
however, is a genuinely rank-one phenomenon. For perturbations of rank two the condition $FT^nF=0$ $(n\geq0)$ is no
longer necessary, as the next example shows.

\begin{example} \label{ex:rank-two-failure}
Let $\dim(\eX)\geq 3$ and let $N\in\pB(\eX)$ be a nilpotent operator of rank two with $N^2\ne 0=N^3$. If $T=N$ and $F=N$, then
$$r(T+\alpha F)=r\bigl((1+\alpha)N\bigr)=|1+\alpha|\, r(N)=0=r(T)\qquad(\alpha\in\bC),$$
while $FT^0F=N^2\ne 0$. Hence the condition $FT^nF=0$ $(n\geq0)$ is not necessary for perturbations of rank two.
Since $N^3=0$, the hypothesis of Lemma~\ref{lem:radius-invariance} holds with $k=2$.\qed
\end{example}

We now prove two more consequences of Theorem~\ref{thm:main}. The first one concerns semigroups of operators.

\begin{corollary} \label{cor:semigroup}
A semigroup $\pT\subseteq \pB(\eX)$ is intransitive if and only if there exists a rank-one operator $F=x\otimes \xi$ such that
\begin{equation} \label{eq:radius-bounded-semigroup}
\sup_{\alpha\in\bC} r(T+\alpha F)<\infty\qquad \text{for every}\; T\in \pT.
\end{equation}
\end{corollary}

\begin{proof}
Suppose that $\eM\in\Lat(\pT)$ is a non-trivial subspace, and let $x\in\eM$, $\xi\in \eM^\perp$ be non-zero. Denote $F=x\otimes \xi$. 
For every $T\in\pT$ and every $n\geq 0$ we have $T^nx\in\eM$ and therefore
$FT^nF=\langle T^nx,\xi\rangle\, x\otimes\xi=0$. By Lemma~\ref{lem:radius-invariance}, $r(T+\alpha F)=r(T)$ for 
all $\alpha\in\bC$ and every $T\in\pT$, which gives \eqref{eq:radius-bounded-semigroup}.

For the opposite implication, suppose that \eqref{eq:radius-bounded-semigroup} holds for a rank-one operator $F=x\otimes\xi$. By
Theorem~\ref{thm:main}, every cyclic subspace $\bigvee\{ T^n x;\; n\geq 0\}$ with $T\in\pT$ is annihilated by $\xi$. Hence the 
subspace $\eM=\bigvee\{ T^n x;\; n\geq 0,\; T\in\pT\}$ is annihilated by $\xi$ as well. On the other hand, $x\in\eM$, that is, 
$\eM\ne\{0\}$. Thus, $\eM$ is a non-trivial subspace of $\eX$. To see that $\eM\in \Lat(\pT)$, choose arbitrary $S$ and $T$ in $\pT$. 
Then $ST^n\in\pT$ because $\pT$ is a semigroup, and therefore $S(T^nx)=(ST^n)x\in\eM$. Since $S$ is linear and bounded and 
$\eM$ is the closed linear span of the vectors $T^nx$ $(n\geq 0,\ T\in\pT)$, it follows that $S\eM\subseteq\eM$. Hence
$\eM\in\Lat(\pT)$ is a non-trivial subspace.
\end{proof}

\begin{corollary} \label{cor:hyperinvariant}
An operator $T\in\pB(\eX)$ has a non-trivial hyperinvariant subspace if and only if there exists
a rank-one operator $F$ such that $\sup_{\alpha\in\bC} r(A+\alpha F)<\infty$ for every $A$ in the
commutant $(T)'$.
\end{corollary}

\begin{proof}
The commutant $(T)'$ is an algebra, hence a semigroup, and by definition $T$ has a non-trivial hyperinvariant subspace 
if and only if $(T)'$ is intransitive. Now apply Corollary~\ref{cor:semigroup}.
\end{proof}

The proof of Corollary~\ref{cor:semigroup} also says where the operator $F$ is to be found. For a non-zero $x\in\eX$, let
\begin{equation} \label{eq:hyperinvariant-generated}
\eN_x=\bigvee\{ Ax;\; A\in (T)'\}
\end{equation}
be the smallest hyperinvariant subspace of $T$ containing $x$. Clearly $\eM_x\subseteq\eN_x$. The operator $T$
has a non-trivial hyperinvariant subspace if and only if $\eN_x\ne\eX$ for some $x\ne 0$. Since $(T)'$ is a unital
algebra, the numbers $\langle A^nx,\xi\rangle$ $(A\in(T)',\ n\geq 0)$ are precisely the numbers
$\langle Ax,\xi\rangle$ $(A\in(T)')$. Hence, by Theorem~\ref{thm:main}, a rank-one
operator $F=x\otimes\xi$ satisfies the condition of Corollary~\ref{cor:hyperinvariant} if and only if
$\xi\in\eN_{x}^{\perp}$.

\section{The spectral radius stability set} \label{sec:stability-set}

Theorem~\ref{thm:main} suggests studying, for a fixed pair of operators, the set of those scalars for which the
perturbation does not increase the spectral radius.

\begin{definition} \label{def:stability-set}
Let $T,F\in \pB(\eX)$. The {\em spectral radius stability set of $T$ in the direction of $F$} is the set of complex
numbers
\begin{equation} \label{eq:stability-set}
K(T,F)=\{ \alpha \in\bC;\; r(T+\alpha F)\leq r(T)\}.
\end{equation}
We shall briefly call $K(T,F)$ the {\em stability set} of $T$ in the direction of $F$.
\end{definition}

Every stability set is non-empty, as $0\in K(T,F)$. If $T$ is quasinilpotent, then $r(T)=0$ and therefore
$K(T,F)=\{\alpha\in\bC;\;\; T+\alpha F\;\text{is quasinilpotent}\}$.
In this notation, Corollary~\ref{cor:isp} and Theorem~\ref{thm:main} say that $T$ has a non-trivial invariant subspace if and only if
$K(T,F)=\bC$ for some rank-one operator $F$. Moreover, for every operator $F$, the equality $K(T,F)=\bC$ forces $r(T+\alpha F)=r(T)$ 
and $\widehat\sigma(T+\alpha F)=\widehat\sigma(T)$ for every $\alpha\in\bC$, by Proposition~\ref{prop:liouville}. For a
quasinilpotent operator, \cite[Theorem 2.3]{Tca1} says in addition that $K(T,F)=\bC$ as soon as $K(T,F)$
contains two distinct non-zero numbers. This will be recovered in Theorem~\ref{thm:quasinilpotent-trichotomy}.

By Proposition~\ref{prop:liouville}, for every operator $F$ we have $K(T,F)=\bC$ if and only if the
spectral radii $r(T+\alpha F)$, $\alpha\in\bC$, are bounded. Corollaries~\ref{cor:semigroup} and \ref{cor:hyperinvariant}
can therefore be restated in this language as follows. A semigroup $\pT\subseteq\pB(\eX)$ is intransitive if and
only if $\bigcap_{T\in\pT}K(T,F)=\bC$ for some rank-one operator $F$. An operator $T$ has a non-trivial hyperinvariant subspace if and 
only if 
\begin{equation*}
\bigcap_{A\in(T)'}K(A,F)=\bC\qquad\text{for some rank-one operator}\; F .
\end{equation*}

All the results of this section rest on the following description of the complement of a stability set, which is
an immediate consequence of Lemma~\ref{lem:eigenvalue-criterion}~(iii).

\begin{lemma} \label{lem:complement-of-K}
Let $T\in\pB(\eX)$ and let $F=x\otimes\xi$ be a rank-one operator. Then
\begin{equation} \label{eq:complement-of-K}
\bC\setminus K(T,F)=\bigl\{ 1/w(\lambda);\;\;\lambda\in\Omega(T),\; w(\lambda)\ne 0\bigr\},
\end{equation}
where $w=w_{T,x,\xi}$.
\end{lemma}

\begin{proof}
By the definition of $K(T,F)$, its complement is the set of all $\alpha\in\bC$ with $r(T+\alpha F)>r(T)$, and
$\alpha=0$ does not belong to it. Let $\alpha\ne 0$. If $r(T+\alpha F)>r(T)$, choose
$\lambda\in\sigma(T+\alpha F)$ with $|\lambda|>r(T)$. Then $\lambda\in\Omega(T)$ and, by
Lemma~\ref{lem:eigenvalue-criterion}~(iii), $\alpha w(\lambda)=1$. Hence $w(\lambda)\ne 0$ and
$\alpha=1/w(\lambda)$. On the other hand, if $\alpha=1/w(\lambda)$ for some $\lambda\in\Omega(T)$ with
$w(\lambda)\ne 0$, then $\lambda\in\sigma(T+\alpha F)$, again by Lemma~\ref{lem:eigenvalue-criterion}~(iii), and
therefore $r(T+\alpha F)\geq|\lambda|>r(T)$.
\end{proof}

Outside the stability set one does not merely find spectrum of the perturbed operator outside the closed disk
of radius $r(T)$. One finds eigenvalues, and with them
hyperinvariant subspaces of the perturbed operator.

\begin{proposition} \label{prop:outside-K-eigenvalue}
Let $T\in\pB(\eX)$, let $F=x\otimes\xi$ be a rank-one operator, and let $w=w_{T,x,\xi}$. If
$\alpha\in\bC\setminus K(T,F)$, then there exists a number $\lambda\in\sigma(T+\alpha F)$ with $|\lambda|>r(T)$. For
every such $\lambda$ the following hold:
\begin{enumerate}
\item $\lambda$ is an eigenvalue of $T+\alpha F$ with the one-dimensional eigenspace
$$\Ker\bigl( T+\alpha F-\lambda I\bigr)=\{ \zeta R_T(\lambda)x;\; \zeta\in\bC\}.$$
\item $\lambda$ is an isolated point of $\sigma(T+\alpha F)$, and the corresponding Riesz projection $P_\lambda$ is of
finite rank. Its rank is the order of the zero of the function $w-1/\alpha$ at $\lambda$.
\end{enumerate}
In particular, $T+\alpha F$ has a one-dimensional hyperinvariant subspace. If $\eX$ is infinite-dimensional, then
$\Image(P_\lambda)$ and $\Ker(P_\lambda)$ are non-trivial hyperinvariant subspaces for $T+\alpha F$, the first of
finite dimension and the second of finite codimension.
\end{proposition}

\begin{proof}
Let $\alpha\in\bC\setminus K(T,F)$. Note that $\alpha\ne 0$. By the definition of the stability set, $r(T+\alpha F)>r(T)$. Hence there 
exists $\lambda\in\sigma(T+\alpha F)$ with $|\lambda|>r(T)$. Such a $\lambda$ lies in $\Omega(T)\subseteq\rho(T)$.

(i) Lemma~\ref{lem:eigenvalue-criterion}~(iii) gives $\alpha w(\lambda)=1$, and
Lemma~\ref{lem:eigenvalue-criterion}~(ii) gives $(T+\alpha F)R_T(\lambda)x=\lambda R_T(\lambda)x$, where
$R_T(\lambda)x\ne 0$. As in the proof of Lemma~\ref{lem:eigenvalue-criterion}~(iii) we have
$\lambda I-T-\alpha F=(\lambda I-T)\bigl( I-\alpha R_T(\lambda)x\otimes\xi\bigr)$, where $\lambda I-T$ is invertible.
Hence $y\in\Ker(T+\alpha F-\lambda I)$ if and only if $y=\alpha\langle y,\xi\rangle R_T(\lambda)x$, which means that the
kernel is spanned by $R_T(\lambda)x$.

(ii) Put $A=T+\alpha F$ and let $\mu\in\Omega(T)$ be such that $\alpha w(\mu)\ne1$. The factorization above and the
formula for $(I-u\otimes\xi)^{-1}$ in Section~\ref{sec:preliminaries}, applied to $u=\alpha R_T(\mu)x$, give
\begin{equation} \label{eq:resolvent-perturbed}
R_A(\mu)=R_T(\mu)+h(\mu)\,\bigl(R_T(\mu)x\bigr)\otimes\bigl(R_T(\mu)^*\xi\bigr),\qquad\text{where}\quad
h(\mu)=\frac{\alpha}{1-\alpha w(\mu)} .
\end{equation}
The function $1-\alpha w$ is analytic on the domain $\Omega(T)$, and it tends to $1$ as $|\mu|\to\infty$. Hence its
zeros are isolated. By Lemma~\ref{lem:eigenvalue-criterion}~(iii), they are the points of $\sigma(A)$ which lie in
$\Omega(T)$. The rest of $\sigma(A)$ lies in the closed disk of radius $r(T)$. Therefore $\lambda$ is an isolated point
of $\sigma(A)$. Let $k\geq1$ be the order of the zero of $1-\alpha w$ at $\lambda$. It is also the order of the pole of
$h$ at $\lambda$.

Let $\gamma$ be a small circle around $\lambda$ such that the closed disk bounded by $\gamma$ lies in $\Omega(T)$ and
contains no other point of $\sigma(A)$. Then $P_\lambda=\frac{1}{2\pi i}\oint_\gamma R_A(\mu)\,d\mu$. The term $R_T(\mu)$
in \eqref{eq:resolvent-perturbed} is analytic inside $\gamma$ and does not contribute. For $\mu$ near $\lambda$ we have
$R_T(\mu)x=\sum_{j\geq0}(\lambda-\mu)^jR_T(\lambda)^{j+1}x$. For every $y\in\eX$ the scalar function
$\mu\mapsto h(\mu)\langle R_T(\mu)y,\xi\rangle$ has a pole of order at most $k$ at $\lambda$. Hence only the terms with
$j\leq k-1$ contribute to $P_\lambda y$, and
$$\Image(P_\lambda)\subseteq\Span\bigl\{R_T(\lambda)x,R_T(\lambda)^2x,\ldots,R_T(\lambda)^kx\bigr\}.$$
In particular, $P_\lambda$ is of finite rank at most $k$.

On the other hand, the coefficient of $(\mu-\lambda)^{-j}$ in the Laurent expansion of $R_A$ at $\lambda$ is
$(A-\lambda I)^{j-1}P_\lambda$ for $j\geq1$, see \cite{Mul}. By \eqref{eq:resolvent-perturbed}, the coefficient of
$(\mu-\lambda)^{-k}$ is a non-zero multiple of $\bigl(R_T(\lambda)x\bigr)\otimes\bigl(R_T(\lambda)^*\xi\bigr)$, which is
non-zero because $R_T(\lambda)$ is invertible. Hence the restriction $N$ of $A-\lambda I$ to $\Image(P_\lambda)$
satisfies $N^{k-1}\ne0$. Since $N$ is nilpotent on the finite-dimensional space $\Image(P_\lambda)$, we get
$\dim\Image(P_\lambda)\geq k$. Thus $\dim\Image(P_\lambda)=k$.

An eigenspace is invariant for every operator commuting with $T+\alpha F$. A Riesz projection commutes with every
operator commuting with $T+\alpha F$, which gives the hyperinvariance of its range and of its kernel. Note that a
projection of finite rank on an infinite-dimensional space is neither $0$ nor $I$.
\end{proof}
In the following proposition, we prove a few basic properties of stability sets.

\begin{proposition} \label{prop:stability-set-basic}
Let $T, F\in\pB(\eX)$ be arbitrary. The following hold for stability sets.
\begin{enumerate}
\item $K(T,0)=\bC$;
\item $K(0,F)=\bC$ if $F$ is quasinilpotent, and $K(0,F)=\{0\}$ if $F$ is not quasinilpotent;
\item $K(\lambda T,\mu F)=\frac{\lambda}{\mu}K(T,F)$ for all non-zero numbers $\lambda,\mu\in\bC$;
\item $K(STS^{-1},SFS^{-1})=K(T,F)$ for every invertible operator $S\in\pB(\eX)$;
\item if $\eM\subseteq \eX$ is an invariant subspace for $T$ and $\Image(F)\subseteq \eM\subseteq\Ker(F)$, then
$K(T,F)=\bC$;
\item if $F$ is of rank one, then $K(T,F)$ is a closed subset of $\bC$.
\end{enumerate}
\end{proposition}

\begin{proof}
The items (i) and (ii) are obvious, the latter because $r(\alpha F)=|\alpha| r(F)$. To prove (iii), let 
$\lambda$ and $\mu$ be non-zero numbers. Then
\begin{align*}
K(\lambda T,\mu F)&=\{ \alpha\in\bC;\; r(\lambda T+\alpha\mu F)\leq r(\lambda T)\}=
\{ \alpha\in\bC;\; |\lambda| r(T+\tfrac{\alpha\mu}{\lambda} F)\leq|\lambda|r(T)\}\\
&=\{ \tfrac{\lambda}{\mu}\beta;\; \beta\in\bC,\; r(T+\beta F)\leq r(T)\}=
\tfrac{\lambda}{\mu}K(T,F).
\end{align*}

(iv) Since $S(T+\alpha F)S^{-1}=STS^{-1}+\alpha\, SFS^{-1}$ and similar operators have the same spectrum, 
we have $r(STS^{-1}+\alpha\, SFS^{-1})=r(T+\alpha F)$ for every $\alpha\in\bC$, as well as $r(STS^{-1})=r(T)$.

(v) If $y\in\eX$, then $Fy\in\Image(F)\subseteq\eM$, hence $T^nFy\in\eM\subseteq\Ker(F)$ and therefore
$FT^nFy=0$. Thus $FT^nF=0$ for all $n\geq 0$, and Lemma~\ref{lem:radius-invariance} applies.

(vi) Let $F=x\otimes\xi$ and $w=w_{T,x,\xi}$. If $w$ vanishes identically on $\Omega(T)$, then $K(T,F)=\bC$ by 
Lemma~\ref{lem:complement-of-K}. If $w\not\equiv0$, then $w$ is a non-constant analytic function on the domain $\Omega(T)$ (it is 
non-constant because $w(\lambda)\to 0$ as $|\lambda|\to\infty$). By the open mapping theorem, $w(\Omega(T))$ is open. Hence 
$w(\Omega(T))\setminus\{ 0\}$ is an open subset of $\bC\setminus\{0\}$, and its image under the homeomorphism 
$\mu\mapsto 1/\mu$ of $\bC\setminus\{0\}$ is open as well. By Lemma~\ref{lem:complement-of-K}, that image is the complement of 
$K(T,F)$. Since $K(T,F)$ has an open complement, it is closed.
\end{proof}

The next theorem is the quantitative refinement of Theorem~\ref{thm:main}.

\begin{theorem} \label{thm:stability-set-structure}
Let $T\in\pB(\eX)$ and let $F=x\otimes\xi$ be a rank-one operator. If $FT^nF=0$ for all $n\geq 0$, then
$K(T,F)=\bC$. If $FT^nF\ne0$ for some $n\geq0$, then $K(T,F)$ is a compact set whose complement is connected.

More precisely, in the latter case, let $m=\min\{n\geq 0;\; \langle T^n x,\xi\rangle\ne 0\}$. Then
\begin{equation} \label{eq:growth-rate}
\lim_{|\alpha|\to\infty}\ \frac{r(T+\alpha F)}{|\alpha|^{1/(m+1)}}\ =\ |\langle T^m x,\xi\rangle|^{1/(m+1)}.
\end{equation}
\end{theorem}

\begin{proof}
Since $FT^nF=\langle T^nx,\xi\rangle\, x\otimes\xi$, the condition $\langle T^n x,\xi\rangle=0$ for all $n\geq 0$
means precisely that $FT^nF=0$ for all $n\geq 0$, and then $K(T,F)=\bC$ by Lemma~\ref{lem:radius-invariance}. 
Assume therefore that $m=\min\{n\geq 0;\; \langle T^n x,\xi\rangle\ne 0\}$ is finite. Consider the function
$$\varphi(z)=\sum_{n=0}^{\infty}\langle T^n x,\xi\rangle z^{n+1}.$$
By \eqref{eq:weak-resolvent-series}, the series converges on the disk $\{ z\in\bC;\; |z|<1/r(T)\}$ and on all of
$\bC$ if $r(T)=0$. Moreover, $\varphi(z)=w(1/z)$ there for $z\ne 0$, where $w=w_{T,x,\xi}$ is the weak resolvent of $T$ 
induced by $x$ and $\xi$. In particular, $\varphi$ is analytic on that disk and, by the definition of $m$, it has a zero of 
order exactly $m+1$ at the origin.

Write $\varphi(z)=\langle T^m x,\xi\rangle z^{m+1}\psi(z)$, where $\psi$ is analytic near the origin and $\psi(0)=1$. Let 
$\varepsilon\in(0,1)$ and choose $\delta>0$, with $\delta<1/r(T)$ if $r(T)>0$, such that $|\psi(z)|\geq 1-\varepsilon$ for $|z|\leq\delta$. 
The function $\varphi$ is not constant. By the open mapping theorem, $\varphi\bigl(\{z\in\bC;\;|z|<\delta\}\bigr)$ is an open 
neighborhood of $0$. Hence it contains a disk $\{z\in\bC;\; |z|<\eta\}$ for some $\eta>0$. Every $\mu\ne0$ in this disk is attained by 
$\varphi$ at some point $z$ with $0<|z|<\delta$, because $\varphi(0)=0$.

Let $\alpha\in\bC$ be such that $|\alpha|>1/\eta$, and put $\mu=1/\alpha$. Choose $z$ with $0<|z|<\delta$ and $\varphi(z)=\mu$, 
and put $\lambda=1/z$. Then $|\lambda|>1/\delta>r(T)$. Hence $\lambda\in\Omega(T)$ and $w(\lambda)=\varphi(z)=1/\alpha$. By 
Lemma~\ref{lem:eigenvalue-criterion}~(iii) we get $\lambda\in\sigma(T+\alpha F)$. Therefore $r(T+\alpha F)\geq|\lambda|>r(T)$, that 
is, $\alpha\notin K(T,F)$. Moreover
$$|\alpha|^{-1}=|\mu|=|\langle T^m x,\xi\rangle|\,|z|^{m+1}|\psi(z)|\geq (1-\varepsilon)\,|\langle T^m x,\xi\rangle|\,|z|^{m+1},$$
and therefore
$$r(T+\alpha F)\geq\frac{1}{|z|}\geq \bigl( (1-\varepsilon)|\langle T^m x,\xi\rangle|\,|\alpha|\bigr)^{1/(m+1)}.$$
In particular $K(T,F)\subseteq\{\alpha\in\bC;\;|\alpha|\leq 1/\eta\}$, which means that $K(T,F)$ is compact by
Proposition~\ref{prop:stability-set-basic}~(vi). Moreover
$$\liminf_{|\alpha|\to\infty}\ \frac{r(T+\alpha F)}{|\alpha|^{1/(m+1)}}\ \geq\ 
\bigl( (1-\varepsilon)\,|\langle T^m x,\xi\rangle|\bigr)^{1/(m+1)}$$
for every $\varepsilon\in(0,1)$, and the lower bound in \eqref{eq:growth-rate} follows on letting $\varepsilon\to 0$.

For the upper bound, let $\varepsilon\in(0,1)$ again. By \eqref{eq:weak-resolvent-series},
$$\lambda^{m+1}w(\lambda)=\langle T^m x,\xi\rangle+\sum_{n>m}\langle T^n x,\xi\rangle\lambda^{m-n}
\to\langle T^m x,\xi\rangle\qquad (|\lambda|\to\infty),$$
hence there exists $R_\varepsilon>r(T)$ such that $|w(\lambda)|\leq(1+\varepsilon)|\langle T^m x,\xi\rangle|\,|\lambda|^{-(m+1)}$ 
whenever $|\lambda|\geq R_\varepsilon$. Let $\alpha\ne 0$ and let $\lambda\in\sigma(T+\alpha F)$ be such that
$|\lambda|\geq R_\varepsilon$. Then $\lambda\in\Omega(T)$, and $w(\lambda)=1/\alpha$ by
Lemma~\ref{lem:eigenvalue-criterion}~(iii). Therefore
$|\alpha|^{-1}\leq(1+\varepsilon)|\langle T^m x,\xi\rangle|\,|\lambda|^{-(m+1)}$, that is,
$$|\lambda|\leq\bigl( (1+\varepsilon)|\langle T^m x,\xi\rangle|\,|\alpha|\bigr)^{1/(m+1)} .$$
Every remaining point of $\sigma(T+\alpha F)$ has modulus smaller than $R_\varepsilon$. Hence
$$r(T+\alpha F)\leq\max\bigl\{ R_\varepsilon,\ \bigl( (1+\varepsilon)|\langle T^m x,\xi\rangle|\,|\alpha|\bigr)^{1/(m+1)}\bigr\} ,$$
which gives 
$\limsup\limits_{|\alpha|\to\infty}r(T+\alpha F)/|\alpha|^{1/(m+1)}\leq\bigl((1+\varepsilon)|\langle T^m x,\xi\rangle|\bigr)^{1/(m+1)}$. 
Letting $\varepsilon\to 0$ and combining the two bounds, we obtain \eqref{eq:growth-rate}.

It remains to prove that $\bC\setminus K(T,F)$ is connected. The weak resolvent $w$ does not vanish identically on $\Omega(T)$, 
hence its zero set $Z(w)$ is discrete and closed in $\Omega(T)$, and $\Omega(T)\setminus Z(w)$ is again a domain. 
By Lemma~\ref{lem:complement-of-K}, $\bC\setminus K(T,F)$ is the image of $\Omega(T)\setminus Z(w)$ under the continuous 
mapping $\lambda\mapsto 1/w(\lambda)$. A continuous image of a connected set is connected.
\end{proof}

Equality \eqref{eq:growth-rate} contains the implication (f)$\Rightarrow$(a) of Theorem~\ref{thm:main}
together with a rate. If $T$ has no non-trivial invariant subspace, then for {\em every} rank-one operator
$F=x\otimes\xi$ the spectral radius $r(T+\alpha F)$ grows like $|\alpha|^{1/(m+1)}$, and it grows linearly
whenever $\langle x,\xi\rangle\ne 0$.

The exponent $1/(m+1)$ in \eqref{eq:growth-rate} can be arbitrarily small. If $\eM_x$ is infinite-dimensional and $k\in\bN$, the 
Hahn--Banach theorem gives $\xi\in\eX^*$ which annihilates $x,Tx,\ldots,T^{k-1}x$ but not $T^kx$, and then 
$r(T+\alpha\,x\otimes\xi)$ grows like $|\alpha|^{1/(k+1)}$.

\section{Stability sets of quasinilpotent operators} \label{sec:quasinilpotent}

In this section we consider quasinilpotent operators, which is the setting of \cite{Tca1}. For such an operator
$T$ we have $r(T)=0$ and $\Omega(T)=\bC\setminus\{0\}$. The stability set $K(T,F)$ consists of all $\alpha\in\bC$ for which
$T+\alpha F$ is quasinilpotent.

We first show that for a quasinilpotent operator $T$ and a rank-one operator $F$, the stability set
$K(T,F)$ takes only three shapes. Instead of the stability of the essential spectrum, which is used in \cite{Tca1}, the proof
below uses Lemma~\ref{lem:complement-of-K}.

\begin{theorem} \label{thm:quasinilpotent-trichotomy}
If $T\in\pB(\eX)$ is quasinilpotent and $F=x\otimes\xi$ is a rank-one operator, then exactly one of the following holds:
\begin{enumerate}
\item $K(T,F)=\bC$;
\item $K(T,F)=\{0,\alpha_0\}$ for some $\alpha_0\ne 0$;
\item $K(T,F)=\{0\}$.
\end{enumerate}
Case (i) occurs if and only if the function
\begin{equation}\label{eq:entire-function}
\varphi(z)=\sum_{n=0}^{\infty}\langle T^n x,\xi\rangle z^{n+1}\qquad(z\in\bC)
\end{equation}
is identically $0$. In case (ii), the function $\varphi$ is transcendental, and $1/\alpha_0$ is the only complex value which it omits.
\end{theorem}

\begin{proof}
By \eqref{eq:weak-resolvent-series}, $\varphi(z)=w_{T,x,\xi}(1/z)$ for $z\ne 0$, and $\varphi(0)=0$. Thus, $\varphi$ is an entire function.
By Lemma~\ref{lem:complement-of-K} we have
\begin{equation} \label{eq:trichotomy-criterion}
\alpha\in K(T,F)\iff 1/\alpha\notin \varphi\bigl(\bC\setminus\{ 0\}\bigr)\qquad (\alpha\ne 0).
\end{equation}
Note that a value $\mu\ne 0$ is attained by $\varphi$ if and only if it is attained at some non-zero $z\in\bC$, because $\varphi(0)=0$. 
Three cases are possible.

If $\varphi$ is identically $0$, then $\langle T^n x,\xi\rangle=0$ for all $n\geq 0$ and therefore $K(T,F)=\bC$,
by Lemma~\ref{lem:radius-invariance}. This is (i).

If $\varphi$ is a non-zero polynomial, then it is non-constant, since a constant $\varphi$ with $\varphi(0)=0$ vanishes 
identically. Hence $\varphi$ is surjective, that is, every $\mu\ne0$ is attained. By \eqref{eq:trichotomy-criterion}, this 
gives $K(T,F)=\{ 0\}$. This is (iii).

If $\varphi$ is transcendental, then by Picard's little theorem \cite[Theorem XII.2.3]{Con}, $\varphi$ attains every complex value with at 
most one exception. The exceptional value cannot be $0$, because $\varphi(0)=0$. If the exceptional value exists and equals some 
$\mu_0\ne 0$, then $K(T,F)=\{ 0,1/\mu_0\}$, which is (ii). If $\varphi$ omits no value, then every $\mu\ne 0$ is attained and 
$K(T,F)=\{ 0\}$, which is (iii) again.

The three cases of $\varphi$ prove the last two assertions. Case (i) arises only for $\varphi\equiv0$, and
case (ii) only for a transcendental $\varphi$ which omits $\mu_0=1/\alpha_0$.
\end{proof}

The three cases in Theorem~\ref{thm:quasinilpotent-trichotomy} all occur already for weighted shifts. 

\begin{example} \label{ex:trichotomy-shift}
Let $1\leq p<\infty$ and let $q$ be the conjugate exponent. As usual, let $\big(e_n\big)_{n\in\bN}\subseteq\ell^p$ denote the 
standard basis and let $\big(e_{n}^{*}\big)_{n\in\bN}\subseteq\ell^q$ be the sequence of the corresponding coordinate functionals. 
For a non-increasing sequence of positive numbers $\omega=(\omega_n)_{n\geq 1}$, let $S_{\omega}$ be the weighted shift on 
$\ell^p$ determined by $S_{\omega} e_n=\omega_n e_{n+1}$. Denote $s_0=1$ and let $s_n=\omega_1\omega_2\cdots\omega_n$. 
It follows that $\|S_{\omega}^{n}\|=s_n$ and therefore $S_{\omega}$ is quasinilpotent whenever $s_{n}^{1/n}\to 0$.

If $x=e_2$ and $\xi=e_{1}^{*}$, then $\langle S_{\omega}^{n}x,\xi \rangle=0$ for every $n\geq 0$. Hence, the entire function $\varphi$ 
from \eqref{eq:entire-function} is identically zero. It follows, by Theorem~\ref{thm:quasinilpotent-trichotomy}, that 
$K(S_{\omega},x\otimes\xi)=\bC$. In the case $x=e_1$ and $\xi=e_{1}^{*}$, we have $\langle S_{\omega}^{n}x,\xi \rangle=0$ for every 
$n\in\bN$ and $\langle x,\xi\rangle=1$. Hence, $\varphi(z)=z$ is a non-zero polynomial, and 
Theorem~\ref{thm:quasinilpotent-trichotomy} gives $K(S_{\omega},x\otimes\xi)=\{0\}$.

Now we will show that for a quasinilpotent weighted shift $S_{\omega}$ whose weight $\omega$ satisfies
\begin{equation} \label{eq:shift-threshold}
\liminf_{n\to\infty}\, n\, s_{n}^{1/n}>0,
\end{equation}
case (ii) of Theorem~\ref{thm:quasinilpotent-trichotomy} occurs as well. Let $x=e_1$ and suppose \eqref{eq:shift-threshold}. We 
claim that for every complex number $\alpha\ne0$ there exists $\xi\in\ell^q$ such that $K(S_{\omega},x\otimes\xi)=\{0,\alpha\}$. 
Observe that by \eqref{eq:shift-threshold} there exist $\varepsilon>0$ and $n_0\in \bN$ such that $n\,s_{n}^{1/n}>\varepsilon$, that is,
$s_n>(\frac{\varepsilon}{n})^n$ for every $n\geq n_0$. Fix a number $\gamma$ such that $0<|\gamma|<\frac{\varepsilon}{e}$ and set
$$\xi=-\frac{1}{\alpha}\sum_{n=0}^{\infty}\frac{\gamma^{n+1}}{(n+1)! s_n} e_{n+1}^{*}.$$
Since $(n+1)!\geq n!\geq (\frac{n}{e})^n$, we have
$$\frac{|\gamma|^{n+1}}{(n+1)! s_n}\leq |\gamma|\frac{|\gamma|^n(\frac{n}{\varepsilon})^n}{(\frac{n}{e})^n}
=|\gamma|\biggl(\frac{e}{\varepsilon}|\gamma|\biggr)^n\qquad \text{for every}\; n\geq n_0.$$
Thus, the coefficients of $\xi$ decay geometrically and therefore $\xi\in\ell^q$. Since, for every $n\geq 0$,
$$\langle S_{\omega}^{n}x,\xi\rangle=\langle s_n e_{n+1}, -\frac{1}{\alpha}\sum_{m=0}^{\infty}
\frac{\gamma^{m+1}}{(m+1)! s_m}e_{m+1}^{*}\rangle=-\frac{1}{\alpha}\frac{\gamma^{n+1}}{(n+1)!},$$
the function from \eqref{eq:entire-function} is
$$ \varphi(z)=-\frac{1}{\alpha}\sum_{n=0}^{\infty}\frac{\gamma^{n+1}}{(n+1)!} z^{n+1}=\frac{1}{\alpha}(1-e^{\gamma z}).$$
Hence, $\varphi$ is an entire function which omits the value $\frac{1}{\alpha}$ and no other, because the function $e^{\gamma z}$ 
omits only $0$. It follows, by \eqref{eq:trichotomy-criterion}, that $K(S_{\omega},x\otimes \xi)=\{0,\alpha\}$.

Note that for $p=2$ and $\omega=(1,\frac{1}{2},\frac{1}{3},\ldots)$ we get the example of \cite[Section 2]{Tca1} after which our 
example has been modeled.\qed
\end{example}

If $T$ is nilpotent, then $\varphi$ is a polynomial for all $x$ and $\xi$. Hence case (ii) occurs only for operators which
are quasinilpotent but not nilpotent. In particular, it never occurs when $\dim(\eX)<\infty$.

This also explains why nilpotent operators carry no information about \cite[Question 1]{Tca1}. Let $T\ne 0$ be nilpotent, and let 
$x\in\Ker(T)$ be non-zero. Then the cyclic subspace $\eM_x=\bC x$ is a non-trivial subspace. Any $\xi\ne 0$ annihilating it gives 
$\varphi\equiv 0$ and therefore $K(T,x\otimes\xi)=\bC$, whereas any $\xi$ with $\langle x,\xi\rangle\ne 0$ gives 
$K(T,x\otimes\xi)=\{ 0\}$. The same $T$ realizes both alternatives. Since \cite[Question 1]{Tca1} asks for the existence of one rank-one 
$F$ with $K(T,F)\ne\{ 0\}$, a negative answer must produce $K(T,F)=\{ 0\}$ for {\em every} rank-one $F$. The next theorem
shows that, for operators with $\limsup_n n\|T^n\|^{1/n}<\infty$, the two-point case occurs only in the form of
Example~\ref{ex:trichotomy-shift}. Under the stronger condition $n\|T^n\|^{1/n}\to0$ on $T$ alone, it excludes the two-point case
for all rank-one operators $F$ at once. For an operator without non-trivial invariant subspaces which satisfies this stronger
condition, it therefore gives $K(T,F)=\{ 0\}$ for every rank-one $F$, by Corollary~\ref{cor:isp}.

\begin{theorem} \label{thm:fast-decay}
Let $T\in\pB(\eX)$ satisfy
\begin{equation} \label{eq:finite-type}
\tau:=\limsup_{n\to\infty}\ n\,\| T^n\|^{1/n}<\infty,
\end{equation}
and let $F=x\otimes\xi$ be a rank-one operator. Then $T$ is quasinilpotent, and the following hold.
\begin{enumerate}
\item For $\alpha_0\ne0$, the stability set $K(T,F)$ equals $\{0,\alpha_0\}$ if and only if the entire function in \eqref{eq:entire-function} 
is $\varphi(z)=\frac{1}{\alpha_0}\bigl(1-e^{\gamma z}\bigr)$ for some $\gamma\in\bC$ such that $0<|\gamma|\leq \tau/e$.
\item If
\begin{equation} \label{eq:fast-decay-hypothesis}
\lim_{n\to\infty}\ n\,\| T^n\|^{1/n}=0,
\end{equation}
then $K(T,F)$ is $\bC$ or $\{0\}$. Moreover, $\varphi$ is either a polynomial or it takes every complex value infinitely
many times.
\end{enumerate}
\end{theorem}

\begin{proof}
By \eqref{eq:finite-type}, $\| T^n\|^{1/n}\to 0$, that is, $T$ is quasinilpotent. Put $a_n=\langle T^nx,\xi\rangle$, and let
$\varphi(z)=\sum_{n\geq 0}a_nz^{n+1}$ be the entire function from \eqref{eq:entire-function}. We first estimate the growth of
$\varphi$. Denote $M_\varphi(r)=\max\{|\varphi(z)|;\; |z|=r\}$ and fix $\tau'>\tau$. Note that $\tau'>0$. Since 
$|a_n|\leq\|x\|\,\|\xi\|\,\| T^n\|$, hypothesis \eqref{eq:finite-type} and $(\|x\|\,\|\xi\|)^{1/n}\to1$ give $n_0\in\bN$ such that 
$|a_n|\leq(\tau'/n)^n$ for $n\geq n_0$. Since $n^n\geq n!$, we have $(\tau'r/n)^n\leq(\tau'r)^n/n!$. Hence there exists a polynomial 
$q_{\tau'}$ such that
\begin{equation} \label{eq:growth-phi}
M_\varphi(r)\leq q_{\tau'}(r)+r\sum_{n\geq n_0}\frac{(\tau' r)^n}{n!}\leq q_{\tau'}(r)+re^{\tau' r}
\qquad(r>0).
\end{equation}
In particular, $\varphi$ has order at most $1$.

Assume that $\varphi$ takes some value $\mu\in\bC$ only finitely many times. Then $\mu-\varphi$ is an entire function of order at 
most $1$, which has finitely many zeros. By Hadamard's factorization theorem \cite[Theorem XI.3.4]{Con}, we have 
\begin{equation} \label{eq:hadamard-form}
\mu-\varphi=p\,e^{g},
\end{equation}
where $p$ is a non-zero polynomial and $g(z)=\beta+\gamma z$ for some $\beta,\gamma\in\bC$.

(i) Assume that $K(T,F)=\{0,\alpha_0\}$. By Theorem~\ref{thm:quasinilpotent-trichotomy}, $\varphi$ omits the value 
$\mu_0=1/\alpha_0$. We apply \eqref{eq:hadamard-form} with $\mu=\mu_0$. Then $p$ has no zeros, because $\mu_0-\varphi$ has 
none. By the fundamental theorem of algebra, $p$ is a non-zero constant. Replacing $\beta$ by $\beta+\log p$, we may assume that
$p=1$. Thus $\mu_0-\varphi=e^{\beta+\gamma z}$. Since $\varphi(0)=0$, we get $e^\beta=\mu_0$, and therefore 
$\varphi(z)=\mu_0\bigl(1-e^{\gamma z}\bigr)$. Here $\gamma\ne0$, because $\gamma=0$ would give $\varphi\equiv0$ and 
$K(T,F)=\bC$. Comparing the Taylor coefficients, we obtain $a_n=-\mu_0\gamma^{n+1}/(n+1)!$ for all $n\geq0$. To prove the 
opposite implication, assume that the numbers $a_n$ are of this form with $\gamma\ne0$. Then 
$\varphi(z)=\mu_0\bigl(1-e^{\gamma z}\bigr)$. This function omits the value $\mu_0$ and no other, because $e^{\gamma z}$ omits
only $0$. By \eqref{eq:trichotomy-criterion}, $K(T,F)=\{0,\alpha_0\}$.

To estimate $\gamma$, note that $n|a_n|^{1/n}\leq(\|x\|\,\|\xi\|)^{1/n}\,n\|T^n\|^{1/n}$, and hence
$\limsup_n n|a_n|^{1/n}\leq \tau$. On the other hand, $\bigl((n+1)!\bigr)^{1/n}\sim n/e$ by Stirling's formula, and therefore
$$n|a_n|^{1/n}=\frac{n\,|\mu_0|^{1/n}\,|\gamma|^{(n+1)/n}}{\bigl((n+1)!\bigr)^{1/n}}\ \to\ e|\gamma|\qquad(n\to\infty).$$
Hence $e|\gamma|\leq \tau$.

(ii) If \eqref{eq:fast-decay-hypothesis} holds, then $\tau=0$, and (i) shows that $K(T,F)$ is not a two-point set, because 
$0<|\gamma|\leq \tau/e=0$ is impossible. By Theorem~\ref{thm:quasinilpotent-trichotomy}, $K(T,F)$ is $\bC$ or $\{ 0\}$. Assume now 
that $\varphi$ takes some value $\mu$ only finitely many times, and let \eqref{eq:hadamard-form} hold. If $\gamma\ne0$, then 
$|p(z)e^{g(z)}|=|p(z)|e^{\re\beta+|\gamma|r}$ for $z=r\bar\gamma/|\gamma|$, and $|p(z)|$ is bounded away from zero for large $r$. 
On the other hand, $|p(z)e^{g(z)}|\leq|\mu|+M_\varphi(r)$ for $|z|=r$. Since $\tau=0$, we may apply \eqref{eq:growth-phi} with 
$0<\tau'<|\gamma|$, and this is impossible for large $r$. Hence $\gamma=0$, and $\varphi=\mu-e^{\beta}p$ is a polynomial. Thus, if 
$\varphi$ is not a polynomial, then it takes every complex value infinitely many times.
\end{proof}

For weighted shifts, Theorem~\ref{thm:fast-decay} and Example~\ref{ex:trichotomy-shift} almost complement each other.
Let $S_{\omega}$ be as in Example~\ref{ex:trichotomy-shift}. If $ns_n^{1/n}\to0$, then case (ii) of
Theorem~\ref{thm:quasinilpotent-trichotomy} does not occur for $S_{\omega}$. If $S_{\omega}$ is quasinilpotent and
$\liminf_n ns_n^{1/n}>0$, then it occurs for every $\alpha_0\ne0$. Only weights with $\liminf_n ns_n^{1/n}=0<\limsup_n ns_n^{1/n}$ 
are not covered. If $\limsup_n ns_n^{1/n}<\infty$, then by Theorem~\ref{thm:fast-decay}~(i) every two-point stability set of $S_\omega$ arises from a function $\varphi$ of the same form $\frac{1}{\alpha_0}\bigl(1-e^{\gamma z}\bigr)$ as in
Example~\ref{ex:trichotomy-shift}. The following example shows that the factor $n$ in \eqref{eq:fast-decay-hypothesis} cannot be
replaced by $n^\theta$ with $\theta<1$.

\begin{example} \label{ex:sharp-exponent}
Let $c>0$ and let $S_{\omega}$ be the weighted shift on $\ell^p$ $(1\leq p<\infty)$ with weights $\omega=(1,2^{-c},3^{-c}, \ldots)$. 
Then $s_n=(n!)^{-c}$. By Stirling's formula, $(n!)^{1/n}\sim n/e$, and therefore $ns_n^{1/n}\sim e^cn^{1-c}$.

(i) If $c\leq 1$, then $ns_n^{1/n}$ tends to $e$ if $c=1$ and to $\infty$ if $c<1$. Hence \eqref{eq:shift-threshold} holds. Since $s_n^{1/n}\to0$, $S_{\omega}$ is quasinilpotent, and Example~\ref{ex:trichotomy-shift} shows that for every $\alpha_0\ne 0$ there exists a
rank-one operator $F$ with $K(S_{\omega},F)=\{ 0,\alpha_0\}$. For $c=1$ we have $n^\theta s_n^{1/n}\to0$ for every $\theta<1$.
Moreover, for $c=1$ we have $\tau=e$ in \eqref{eq:finite-type}, since $\|S_\omega^n\|=s_n$. By Theorem~\ref{thm:fast-decay}~(i),
the two-point stability sets $K(S_\omega,x\otimes\xi)$ are exactly those for which
$\varphi(z)=\frac{1}{\alpha_0}\bigl(1-e^{\gamma z}\bigr)$ with $0<|\gamma|\leq1$.

(ii) If $c>1$, then $ns_n^{1/n}\to0$. By Theorem~\ref{thm:fast-decay}~(ii), $K(S_{\omega},F)$ is either $\bC$ or $\{ 0\}$ for
every rank-one operator $F$.\qed
\end{example}

Proposition~\ref{prop:outside-K-eigenvalue} and Theorem~\ref{thm:quasinilpotent-trichotomy} together show that a
quasinilpotent operator acquires non-zero eigenvalues along every rank-one direction $x\otimes\xi$ with
$\langle x,\xi\rangle\ne 0$.

\begin{corollary} \label{cor:small-perturbation-hyperinvariant}
Let $T\in\pB(\eX)$ be quasinilpotent and let $F=x\otimes\xi$ be a rank-one operator with $\langle x,\xi\rangle\ne 0$. 
Then for every $\alpha\ne0$, with at most one exception, the operator $T+\alpha F$ has a non-zero eigenvalue with a
one-dimensional eigenspace. In particular, $T+\alpha F$ has a non-trivial hyperinvariant subspace for these $\alpha$. If $T$
satisfies \eqref{eq:fast-decay-hypothesis}, the exception does not occur.
\end{corollary}

\begin{proof}
Since $FT^0F=\langle x,\xi\rangle\, x\otimes\xi\ne 0$, Theorem~\ref{thm:quasinilpotent-trichotomy} leaves only
the cases $K(T,F)=\{ 0\}$ and $K(T,F)=\{ 0,\alpha_0\}$. For $\alpha\notin K(T,F)$ apply
Proposition~\ref{prop:outside-K-eigenvalue}. Since $r(T)=0$, the eigenvalue is non-zero.
If $T$ satisfies \eqref{eq:fast-decay-hypothesis}, then $K(T,F)=\{ 0\}$ by Theorem~\ref{thm:fast-decay}.
\end{proof}

Picard's great theorem gives more information about the eigenvalues than Corollary~\ref{cor:small-perturbation-hyperinvariant}. 
The following proposition is essentially \cite[Proposition 2.4]{Tca1}. We add the count of the eigenvalues with their algebraic 
multiplicities in (i) and the last assertion of (ii).

\begin{proposition} \label{prop:eigenvalue-count}
Let $T\in\pB(\eX)$ be a quasinilpotent operator, and let $F=x\otimes\xi$ be a rank-one operator. Assume that the entire
function $\varphi$ from \eqref{eq:entire-function} is not identically zero.
\begin{enumerate}
\item If $\varphi$ is a polynomial of degree $d$, then for every $\alpha\ne0$ the operator $T+\alpha F$ has exactly $d$ non-zero 
eigenvalues, counted with their algebraic multiplicities.
\item If $\varphi$ is not a polynomial, then for every $\alpha\ne0$, with at most one exception, the operator $T+\alpha F$ has infinitely 
many non-zero eigenvalues. If $T$ satisfies \eqref{eq:fast-decay-hypothesis}, the exception does not occur.
\end{enumerate}
In both cases, every non-zero eigenvalue of $T+\alpha F$ has a one-dimensional eigenspace, and the non-zero eigenvalues
can accumulate only at $0$.
\end{proposition}

\begin{proof}
Let $\alpha\ne0$ be arbitrary. By Lemma~\ref{lem:eigenvalue-criterion}~(iii) and the equality $\varphi(z)=w_{T,x,\xi}(1/z)$, the
non-zero points of $\sigma(T+\alpha F)$ are the numbers $1/z$, where $z$ runs over the solutions of $\varphi(z)=1/\alpha$. These 
solutions form a discrete set. Hence the points $1/z$ can accumulate only at $0$. If such a point exists, then $r(T+\alpha F)>0=r(T)$, 
that is, $\alpha\notin K(T,F)$. By Proposition~\ref{prop:outside-K-eigenvalue}, each point $1/z$ is an isolated point of the spectrum 
and an eigenvalue with a one-dimensional eigenspace. Since $z\mapsto1/z$ is biholomorphic near every $z\ne0$, the multiplicity of 
$z$ as a solution of $\varphi(z)=1/\alpha$ equals the order of the zero of $w_{T,x,\xi}-1/\alpha$ at $1/z$. By
Proposition~\ref{prop:outside-K-eigenvalue}~(ii), this is the algebraic multiplicity of the eigenvalue $1/z$.

(i) If $\varphi$ is a polynomial of degree $d$, then the equation $\varphi(z)=1/\alpha$ has $d$ solutions, counted with multiplicities, 
and none of them is $0$. This proves (i).

(ii) An entire function which is not a polynomial takes every complex value infinitely many times, with at most one exception. This 
follows from Picard's great theorem \cite[Corollary XII.4.4]{Con}. Under \eqref{eq:fast-decay-hypothesis}, $\varphi$ has no
exceptional value, by Theorem~\ref{thm:fast-decay}~(ii).
\end{proof}

For quasinilpotent operators, Proposition~\ref{prop:eigenvalue-count} gives a version of Corollary~\ref{cor:isp} in which bounded 
spectral radii are replaced by finite spectra. The next corollary shows that it is enough that the spectrum of $T+\alpha F$ is finite for 
two distinct non-zero values of $\alpha$.

\begin{corollary} \label{cor:finite-spectrum}
For a quasinilpotent operator $T\in\pB(\eX)$, the following assertions are equivalent:
\begin{equivalent}
\item $T$ has a non-trivial invariant subspace;
\item there exists a rank-one operator $F$ such that $T+\alpha F$ is quasinilpotent for every $\alpha\in\bC$;
\item there exist a rank-one operator $F$ and two distinct non-zero numbers $\alpha_1,\alpha_2\in\bC$ such that the
spectra $\sigma(T+\alpha_1F)$ and $\sigma(T+\alpha_2F)$ are finite.
\end{equivalent}
If $T$ has no non-trivial invariant subspace, then for every rank-one operator $F$ the operator $T+\alpha F$ has
infinitely many non-zero eigenvalues for every $\alpha\ne0$ with at most one exception.
\end{corollary}

\begin{proof}
(a)$\Rightarrow$(b) is contained in Corollary~\ref{cor:isp}, and (b)$\Rightarrow$(c) is obvious. Assume (c), and let $F=x\otimes\xi$.
If the entire function $\varphi$ from \eqref{eq:entire-function} is identically zero, then (a) holds by Theorem~\ref{thm:main}. Suppose 
that $\varphi\not\equiv0$. By Lemma~\ref{lem:eigenvalue-criterion}~(iii), the non-zero points of $\sigma(T+\alpha_iF)$ are the 
numbers $1/z$, where $\varphi(z)=1/\alpha_i$ (see the proof of Proposition~\ref{prop:eigenvalue-count}). Since these spectra are 
finite, $\varphi$ takes each of the two distinct values $1/\alpha_1$ and $1/\alpha_2$ only finitely many times. Hence, by 
Proposition~\ref{prop:eigenvalue-count}~(ii), $\varphi$ is a polynomial. If $d$ is its degree, then $\langle T^nx,\xi\rangle=0$ for all 
$n\geq d$, that is, $\xi$ annihilates $\eM_{T^dx}$. Since every subspace is invariant for the zero operator, we may assume that 
$T\ne0$. If $T^dx\ne0$, then $\eM_{T^dx}$ is a non-trivial invariant subspace for $T$, by Lemma~\ref{lem:weak-resolvent-vanishing}. 
On the other hand, if $T^dx=0$, then $\Ker(T)$ is a non-trivial invariant subspace for $T$. This gives (a). The invariant subspace 
$\eM_{T^dx}$ appears in the proof of \cite[Theorem 2.3]{Tca1} and in \cite[Lemma 3.10]{SW14}. For the last assertion, assume that $T$ 
has no non-trivial invariant subspace. If $F=x\otimes\xi$ is a rank-one operator, then $\varphi\not\equiv0$ by Theorem~\ref{thm:main}, 
and $\varphi$ is not a polynomial by the proof of (c)$\Rightarrow$(a). Now we apply Proposition~\ref{prop:eigenvalue-count}~(ii).
\end{proof}

By Corollary~\ref{cor:isp}, a rank-one operator $F$ with $K(T,F)=\bC$ exists if and only if $T$ has a non-trivial invariant subspace. For a 
quasinilpotent $T$, \cite[Question 1]{Tca1} asks only for a rank-one $F$ with $K(T,F)\ne\{ 0\}$. By 
Theorem~\ref{thm:quasinilpotent-trichotomy} the two demands differ only in the two-point case $K(T,F)=\{ 0,\alpha_0\}$.
Gallardo-Guti\'errez and Read \cite[Theorem 4.2 and Main Theorem 1]{GGR} constructed a quasinilpotent operator $Q$ on $\ell^1$ 
such that $p(Q)$ has no non-trivial invariant subspace for {\em every} non-constant analytic germ $p$, see also \cite{Read97}. By 
Corollary~\ref{cor:isp}, there exists no rank-one $F$ with $K(Q,F)=\bC$. By Theorem~\ref{thm:quasinilpotent-trichotomy}, every 
$K(Q,F)$ is $\{ 0\}$ or a two-point set $\{ 0,\alpha_0\}$, and \cite[Question 1]{Tca1}, applied to $Q$, asks whether the second alternative 
occurs. By Corollary~\ref{cor:finite-spectrum}, the operator $Q+\alpha F$ has infinitely many non-zero eigenvalues for every 
$\alpha\ne0$ with at most one exception. If some power $Q^k$ satisfied \eqref{eq:fast-decay-hypothesis}, then 
Theorem~\ref{thm:fast-decay} and Corollary~\ref{cor:isp} would give $K(Q^k,F)=\{0\}$ for every rank-one $F$, since $Q^k$ has no 
non-trivial invariant subspace. This would answer \cite[Question 1]{Tca1} negatively.

\section{Perturbations of higher rank and invariant half-spaces} \label{sec:perturbation-higher-rank}

In this section $\eX$ is infinite-dimensional, and $F$ is of finite rank. The criterion of
Lemma~\ref{lem:eigenvalue-criterion} (iii) becomes a determinant criterion (Proposition~\ref{prop:finite-rank}).
However, Corollary~\ref{cor:isp} does not extend. Bounded spectral radii along a direction of rank two carry no
information about invariant subspaces (Corollary~\ref{cor:finite-rank-negative}). At the end of the section we relate
our results to the invariant half-spaces studied in \cite{Tca3, Tca2}.

\begin{proposition} \label{prop:finite-rank}
Let $T\in\pB(\eX)$ and let $F=\sum_{i=1}^{n}x_i\otimes\xi_i$ be an operator of finite rank $n\geq 1$. For $\lambda\in\rho(T)$, let 
$M(\lambda)$ be the $n\times n$ matrix with entries $m_{ij}(\lambda)=\langle R_T(\lambda)x_j,\xi_i\rangle$ $(1\leq i,j\leq n)$. Let 
$\alpha\in\bC$ and $\lambda\in\rho(T)$. Then $\lambda\in\sigma(T+\alpha F)$ if and only if $\det\bigl(I-\alpha M(\lambda)\bigr)=0$.
\end{proposition}

\begin{proof}
As in the proof of Lemma~\ref{lem:eigenvalue-criterion}~(iii), we have
$\lambda I-T-\alpha F=(\lambda I-T)\bigl(I-\alpha R_T(\lambda)F\bigr)$. Put $A_\lambda=R_T(\lambda)F$ and let $\eV_\lambda$ be 
the subspace spanned by $R_T(\lambda)x_1,\ldots,R_T(\lambda)x_n$. Since $F$ has rank $n$, the vectors $x_1,\ldots,x_n$ are linearly 
independent. Since $R_T(\lambda)$ is injective, the vectors $R_T(\lambda)x_1,\ldots,R_T(\lambda)x_n$ are linearly independent as well, 
and $\dim\eV_\lambda=n$. Moreover, $A_\lambda\eX\subseteq\eV_\lambda$ and
$$A_\lambda R_T(\lambda)x_j=\sum_{i=1}^n m_{ij}(\lambda)R_T(\lambda)x_i\qquad(1\leq j\leq n).$$
Thus $\eV_\lambda$ is invariant for $A_\lambda$, and the matrix of $A_\lambda|_{\eV_\lambda}$ with respect to this basis is 
$M(\lambda)$. If $(I-\alpha A_\lambda)y=0$, then $y=\alpha A_\lambda y\in\eV_\lambda$. Consequently,
$I-\alpha A_\lambda$ is injective if and only if its restriction to $\eV_\lambda$ is injective, that is, if and only if
$\det\bigl(I-\alpha M(\lambda)\bigr)\ne0$. Since $A_\lambda$ has finite rank, $I-\alpha A_\lambda$ is invertible if and
only if it is injective. The factorization above now proves the assertion.
\end{proof}

As a first consequence, we describe when the stability set is the whole plane. The following
proposition extends the equivalence of (a), (c) and (d) in Theorem~\ref{thm:main} to operators of finite rank.

\begin{proposition} \label{prop:finite-rank-nilpotent}
Let $T$, $F$ and $M(\lambda)$ be as in Proposition~\ref{prop:finite-rank}. The following assertions are equivalent:
\begin{equivalent}
\item $K(T,F)=\bC$;
\item $\sup_{\alpha\in\bC}r(T+\alpha F)<\infty$;
\item $M(\lambda)$ is a nilpotent matrix for every $\lambda\in\Omega(T)$.
\end{equivalent}
In this case
$$\Tr\bigl( T^mF\bigr)=\sum_{i=1}^{n}\langle T^mx_i,\xi_i\rangle=0\qquad (m\geq 0).$$
\end{proposition}

\begin{proof}
Assertions (a) and (b) are equivalent by Proposition~\ref{prop:liouville}. Assume (a) and let $\lambda\in\Omega(T)$. If $\mu\ne0$ were 
an eigenvalue of $M(\lambda)$, then $\det\bigl(I-\mu^{-1}M(\lambda)\bigr)=0$, and Proposition~\ref{prop:finite-rank} would give 
$\lambda\in\sigma(T+\mu^{-1}F)$. Then $r(T+\mu^{-1}F)\geq|\lambda|>r(T)$, which contradicts (a). Hence, all eigenvalues of 
$M(\lambda)$ vanish, which means that $M(\lambda)$ is nilpotent. If (c) holds, then $\det\bigl(I-\alpha M(\lambda)\bigr)=1$ for every
$\alpha\in\bC$ and every $\lambda\in\Omega(T)$. By Proposition~\ref{prop:finite-rank}, 
$\sigma(T+\alpha F)\cap\Omega(T)=\emptyset$, that is, $r(T+\alpha F)\leq r(T)$ for every $\alpha$, and (a) follows.

If the assertions hold, then $\Tr\bigl(M(\lambda)\bigr)=\sum_i\langle R_T(\lambda)x_i,\xi_i\rangle=0$ for every 
$\lambda\in\Omega(T)$. Expanding each summand by \eqref{eq:weak-resolvent-series} and comparing coefficients gives
$\sum_i\langle T^mx_i,\xi_i\rangle=0$ for every $m\geq0$.
\end{proof}

For $n=1$, the nilpotency of the $1\times1$ matrix $M(\lambda)=w(\lambda)$ is equivalent to the vanishing of the weak resolvent. 
Hence Proposition~\ref{prop:finite-rank-nilpotent} contains the implication (d)$\Rightarrow$(a) of Theorem~\ref{thm:main}. 
For $n\geq2$ the trace condition is weaker than $FT^mF=0$ $(m\geq0)$, and Example~\ref{ex:rank-two-failure} shows
that $FT^mF=0$ need not hold. By Corollary~\ref{cor:finite-rank-negative} below, the nilpotency of $M(\lambda)$ alone does 
not produce an invariant subspace. In the next proposition we add a condition which gives a non-trivial invariant subspace for $T$.

\begin{proposition} \label{prop:common-kernel}
Let $T$, $F=\sum_{i=1}^{n}x_i\otimes\xi_i$ and $M(\lambda)$ be as in Proposition~\ref{prop:finite-rank}.
Assume that there exists a non-zero vector $(\beta_1,\ldots,\beta_n)\in\bC^n$ such that
\begin{equation} \label{eq:common-kernel}
\sum_{i=1}^{n}\beta_i\,m_{ij}(\lambda)=0\qquad (1\leq j\leq n,\ \lambda\in\Omega(T)).
\end{equation}
Then $\eM=\bigvee\{ T^kx_j;\; k\geq 0,\ 1\leq j\leq n\}$ is a non-trivial invariant subspace for $T$.
\end{proposition}

\begin{proof}
Denote $\xi=\sum_{i=1}^{n}\beta_i\xi_i$. Since $F$ has rank $n$, the functionals $\xi_1,\ldots,\xi_n$ are linearly
independent. Hence $\xi\ne0$, and for every $j$ and every $\lambda\in\Omega(T)$ we have
$$w_{T,x_j,\xi}(\lambda)=\sum_{i=1}^{n}\beta_i\langle R_T(\lambda)x_j,\xi_i\rangle=\sum_{i=1}^{n}\beta_i\,m_{ij}(\lambda)=0.$$
By Lemma~\ref{lem:weak-resolvent-vanishing}, $\eM_{x_j}\subseteq\Ker(\xi)$ for every $j$, and therefore
$\eM\subseteq\Ker(\xi)\ne\eX$. On the other hand, $x_1\in\eM$, which gives $\eM\ne\{ 0\}$. Clearly, $\eM$ is invariant for $T$.
\end{proof}

\begin{example} \label{ex:moving-kernel}
We show that $K(T,F)=\bC$ does not imply \eqref{eq:common-kernel}. Let $(e_n)_{n\in\bN}$ be the standard basis of
$\ell^p$ $(1\leq p<\infty)$, and let $(e_n^*)_{n\in\bN}$ be the coordinate functionals. Denote by $S$ the unilateral shift, that is, 
$Se_n=e_{n+1}$, and let $F=x_1\otimes\xi_1+x_2\otimes\xi_2$, where $x_1=e_1$, $\xi_1=e_2^*$, $x_2=e_2$ and $\xi_2=-e_3^*$. Since 
$R_S(\lambda)e_j=\sum_{k\geq0}\lambda^{-k-1}e_{j+k}$ for $|\lambda|>1$, we have
$$M(\lambda)=\begin{pmatrix}\lambda^{-2}&\lambda^{-1}\\-\lambda^{-3}&-\lambda^{-2}\end{pmatrix}\qquad(|\lambda|>1).$$
The trace and the determinant of $M(\lambda)$ are $0$. Hence $M(\lambda)$ is nilpotent, and $K(S,F)=\bC$ by
Proposition~\ref{prop:finite-rank-nilpotent}. For a fixed $\lambda$, the vectors $(\beta_1,\beta_2)\in\bC^2$ which satisfy 
\eqref{eq:common-kernel} are the multiples of $(1,\lambda)$. Hence \eqref{eq:common-kernel} fails. Note that this follows also from 
Proposition~\ref{prop:common-kernel}, since $\bigvee\{ S^k e_1,S^k e_2;\; k\geq 0\}=\ell^p$.\qed
\end{example}

It was observed in \cite[Section 4]{Tca1} that, for an operator $T$ and a nilpotent operator $N$ of rank one, the operator $(I-N)T(I+N)$ 
is similar to $T$ and differs from $T$ by an operator of rank at most two. The next proposition gives a square-zero operator $F$ of rank 
two such that $T+\alpha F$ is similar to $T$ for every $\alpha\in\bC$. Its proof rests on a simple identity. Let $S,T\in\pB(\eX)$ and 
$S^2=0$. Then $(I+\alpha S)^{-1}=I-\alpha S$ and
\begin{equation} \label{eq:similarity-identity}
(I+\alpha S)T(I-\alpha S)=T+\alpha(ST-TS)-\alpha^2STS\qquad(\alpha\in\bC).
\end{equation}
Hence, if moreover $STS=0$, then $T+\alpha(ST-TS)$ is similar to $T$ for every $\alpha\in\bC$.

\begin{proposition} \label{prop:rank-two-similarity}
Let $T\in\pB(\eX)$ be such that $T-\mu I$ has rank at least two for every $\mu\in\bC$. Then there exists an operator
$F\in\pB(\eX)$ of rank two such that $F^2=0$ and $T+\alpha F$ is similar to $T$ for every $\alpha\in\bC$.
\end{proposition}

\begin{proof}
By \eqref{eq:similarity-identity}, it is enough to find $S\in\pB(\eX)$ such that $S^2=0$, $STS=0$, $(ST-TS)^2=0$ and
$ST-TS$ has rank two. We use the fact that $u_1\otimes\eta_1+u_2\otimes\eta_2$ has rank two if both pairs $u_1,u_2\in\eX$ and 
$\eta_1,\eta_2\in\eX^*$ are linearly independent.

First, assume that $T-\mu I$ has infinite rank for every $\mu\in\bC$. Then $T$ is not a scalar multiple of $I$. Hence there exists a
vector $x\in\eX$ such that $x$ and $Tx$ are linearly independent. Let $\eL=\Span\{x,Tx,T^2x\}$ and let $\eW=\eL^\perp$. Since $\eL$ 
is finite-dimensional, $\eW$ is infinite-dimensional. We claim that there exists a functional $\xi\in\eW$ such that $\xi$ and $T^*\xi$ are
linearly independent. If such $\xi$ does not exist, then every non-zero functional in $\eW$ is an eigenvector of $T^*$. The sum of two 
eigenvectors for distinct eigenvalues is not an eigenvector. Hence there exists $\mu\in\bC$ such that 
$\eW\subseteq\Ker(T^*-\mu I)=\Image(T-\mu I)^\perp$. By the Hahn--Banach theorem, $\Image(T-\mu I)\subseteq\eL$, and
$T-\mu I$ has finite rank, which is a contradiction. Put $S=x\otimes\xi$. Then $S^2=\langle x,\xi\rangle S=0$,
$STS=\langle Tx,\xi\rangle S=0$ and $F=ST-TS=x\otimes T^*\xi-Tx\otimes\xi$. Hence $F$ has rank two. Its range is $\Span\{x,Tx\}$, and 
$Fx=0$ and $FTx=0$ because $\xi$ annihilates $x$, $Tx$ and $T^2x$. Thus $F^2=0$.

It remains to consider the case $T=\mu I+B$ for some $\mu\in\bC$ and some operator $B$ of finite rank. By the assumption, $B$ 
has rank at least two. Choose $x_1,x_2\in\eX$ such that $Bx_1$ and $Bx_2$ are linearly independent. Since $\eX^*$ is 
infinite-dimensional, there exist linearly independent functionals $\xi_1,\xi_2$ which annihilate $\Image(B)+\Span\{x_1,x_2\}$. If 
$S=x_1\otimes\xi_1+x_2\otimes\xi_2$, then $S^2=0$ and $SB=0$. Hence $ST=\mu S$, $TS=\mu S+BS$ and $STS=0$. Moreover, 
$F=ST-TS=-BS=-Bx_1\otimes\xi_1-Bx_2\otimes\xi_2$ has rank two, and $F^2=BSBS=0$.
\end{proof}

The rank condition in Proposition~\ref{prop:rank-two-similarity} is also necessary. Let
$\operatorname{rank}(T-\mu I)\leq1$ for some $\mu\in\bC$, and let $T+\alpha F$ be similar to $T$ for every
$\alpha\in\bC$. Then $\operatorname{rank}\bigl(F+\alpha^{-1}(T-\mu I)\bigr)\leq1$ for every $\alpha\ne0$. Since the
operators of rank at most one form a closed set, letting $|\alpha|\to\infty$ we get $\operatorname{rank}F\leq1$.

\begin{corollary} \label{cor:finite-rank-negative}
There exist a quasinilpotent operator $T\in\pB(\ell^1)$ without non-trivial invariant subspaces and an operator
$F\in\pB(\ell^1)$ of rank two with $F^2=0$ such that, for every $\alpha\in\bC$, the operator $T+\alpha F$ is
quasinilpotent and has no non-trivial invariant subspace.
\end{corollary}

\begin{proof}
By \cite{Read97}, there exists a quasinilpotent operator $T$ on $\ell^1$ without non-trivial invariant subspaces. If 
$T-\mu I$ had finite rank for some $\mu\in\bC$, then $\Ker(T-\mu I)$ would be a non-trivial invariant subspace for $T$, because it has 
finite codimension and $T\ne\mu I$. Hence Proposition~\ref{prop:rank-two-similarity} gives an operator $F$ of rank two such that 
$F^2=0$ and $T+\alpha F$ is similar to $T$ for every $\alpha\in\bC$. Similarity preserves the spectrum and the lattice of invariant 
subspaces.
\end{proof}

Tcaciuc \cite[Theorem 1.1]{Tca2} and, independently, M\"uller \cite[Theorem 3.5]{Mul20} proved that, for every operator $T$ and every 
$\varepsilon>0$, there exists an operator $F$ of rank at most one such that $\| F\|\leq\varepsilon$ and $T+F$ has an invariant 
half-space. The invariant subspaces in Theorem~\ref{thm:main} are the cyclic subspaces $\eM_x$. It is natural to ask when they are 
half-spaces. For $x\in\eX$, let
$$\Xi_x=\{\xi\in\eX^*;\ K(T,x\otimes\xi)=\bC\}.$$
By Theorem~\ref{thm:main}, $\Xi_x=\eM_x^\perp$.

\begin{corollary} \label{cor:half-space}
Let $T\in\pB(\eX)$, let $0\ne x\in\eX$ and let $(\xi_n)_{n=1}^{\infty}\subseteq\eX^*$ be a sequence of linearly 
independent functionals such that $\sup_{\alpha\in\bC}r\bigl( T+\alpha\, x\otimes\xi_n\bigr)<\infty$ for all $n\in\bN$.
Then $\eM_x=\bigvee\{ T^mx;\; m\geq0\}$ is an invariant subspace for $T$ of infinite codimension. 
If, moreover, $\eM_x$ is infinite-dimensional, then $\eM_x$ is an invariant half-space for $T$.
\end{corollary}

\begin{proof}
By Theorem~\ref{thm:main}, $\xi_n\in\Xi_x=\eM_x^\perp$ for every $n$. Hence $\eM_x^\perp$ is infinite-dimensional. A closed 
subspace has infinite codimension if and only if its annihilator is infinite-dimensional \cite[Lemma 1.4]{APTT}. Hence $\eM_x$ has 
infinite codimension. The second assertion is then immediate.
\end{proof}

The following proposition characterizes the operators with an invariant half-space. In the proof, we use Kaplansky's lemma \cite{Kap}. 
It says that an operator $S\in\pB(\eX)$ is algebraic if, for every vector $x$, there exists a non-zero polynomial $p_x$ such that 
$p_x(S)x=0$.

\begin{proposition} \label{prop:half-space-characterisation}
An operator $T\in\pB(\eX)$ has an invariant half-space if and only if one of the following holds:
\begin{enumerate}
\item some eigenspace $\Ker(T-\mu I)$ of $T$ is infinite-dimensional;
\item there exists $x\in\eX$ such that both $\eM_x$ and $\Xi_x$ are infinite-dimensional.
\end{enumerate}
\end{proposition}

\begin{proof}
Assume that (i) holds, and let $\eE=\Ker(T-\mu I)$. Every subspace of $\eE$ is invariant for $T$. We choose
inductively vectors $x_k\in\eE$ and functionals $\eta_k\in\eX^*$ such that $\langle x_j,\eta_j\rangle=1$ and 
$\langle x_j,\eta_k\rangle=0$ for $j\ne k$. If $x_1,\ldots,x_k$ and $\eta_1,\ldots,\eta_k$ are already chosen, let $x_{k+1}$ be a non-zero 
vector in $\eE\cap\Ker(\eta_1)\cap\cdots\cap\Ker(\eta_k)$. It is not in the span of $x_1,\ldots,x_k$. By the Hahn--Banach
theorem, there exists $\eta_{k+1}\in\eX^*$ which vanishes on $x_1,\ldots,x_k$ and satisfies $\langle x_{k+1},\eta_{k+1}\rangle=1$. Let 
$\eL$ be the closed linear span of $\{x_{2n};\; n\in\bN\}$. It is an infinite-dimensional invariant subspace for $T$, 
annihilated by the linearly independent functionals $\{\eta_{2n-1};\; n\in\bN\}$. Hence $\eL$ has infinite codimension, by 
\cite[Lemma 1.4]{APTT}. Thus $\eL$ is an invariant half-space for $T$. If (ii) holds, then $\eM_x$ is an invariant half-space by 
Corollary~\ref{cor:half-space}.

To prove the opposite implication, let $\eM$ be an invariant half-space for $T$. Then $\eM^\perp$ is
infinite-dimensional. For every $x\in\eM$, we have $\eM_x\subseteq\eM$ and therefore $\Xi_x=\eM_x^\perp\supseteq\eM^\perp$.
Hence $\Xi_x$ is infinite-dimensional for every $x\in\eM$. If $\eM_x$ is infinite-dimensional for some $x\in\eM$, then
(ii) holds. Assume that $\eM_x$ is finite-dimensional for every $x\in\eM$. Then, for every $x\in\eM$, there exists a
non-zero polynomial $p_x$ such that $p_x(T)x=0$. By Kaplansky's lemma, the restriction $S=T|_\eM$ is algebraic. Let
$q(z)=\prod_{j=1}^k(z-\mu_j)^{k_j}$ be a non-zero polynomial such that $q(S)=0$. Then $\eM$ is the direct sum of the
subspaces $\eN_j=\Ker(S-\mu_jI)^{k_j}$ $(1\leq j\leq k)$. Since $\eM$ is infinite-dimensional, one of them, say $\eN_1$,
is infinite-dimensional. The operator $N=(S-\mu_1I)|_{\eN_1}$ satisfies $N^{k_1}=0$ and
$\dim\Ker(N^{i})\leq i\dim\Ker(N)$ for every $i\in\bN$. Hence $\Ker(N)$ is infinite-dimensional. Since
$\Ker(N)\subseteq\Ker(T-\mu_1I)$, the assertion (i) holds.
\end{proof}

Since $\Xi_x=\eM_x^\perp$, condition (ii) says that the cyclic subspace $\eM_x$ is a half-space, by
\cite[Lemma 1.4]{APTT}. Hence an operator has an invariant half-space if and only if some eigenspace is
infinite-dimensional or some cyclic subspace is a half-space. Case (i) is used also in the proofs of
\cite[Theorem 2.6]{TW} and \cite[Theorem 3.5]{Mul20}.

\subsection*{Acknowledgements}
The first author was supported by the Slovenian Research and Innovation Agency program P2-0268.
The second, third, and fifth authors were supported by the Slovenian Research and Innovation Agency program P1-0222.
The fourth author was supported by GA CR/NCN grant 25-15444K and by the Czech Academy of Sciences (RVO:67985840).
The fifth author is also a member of the University of Ljubljana, KTT21 project group (grant
SN-ZRD/22-27/0510).

\subsection*{Data availability}
No data were used for the research described in the article.

\subsection*{Declaration of generative AI and AI-assisted technologies in the manuscript preparation process}
During the preparation of this work, the authors used Claude (Anthropic; models Sonnet 5.5, Opus 5, and Opus 5.5) to suggest 
statements, search the literature, examine mathematical arguments, and edit the language. Claude wrote first drafts of the statements 
and proofs of Lemma 5.2, Proposition 5.3, Theorem 5.5, and a substantial part of Section 7. It also wrote first drafts of Example 4.2, 
Proposition 4.3, Theorem 6.1, and Corollary 6.5, based on the authors' ideas, and contributed to Lemma 3.2, Lemma 4.1, Theorem 4.4, 
Theorem 6.3, and Proposition 7.5. Claude first suggested Proposition 6.6 and Corollary 6.7, but they turned out to be essentially known
and are attributed to \cite{Tca1} in the text. The main problem, the definition of stability sets, the approach, and the main implications 
of the obtained results are due to the authors. Every proof was checked line by line by the authors, and the text was revised and 
rewritten by the authors. The novelty of the results was checked against the literature (see the attributions to \cite{Tca1} and \cite{Aup}).
The authors take full responsibility for the content of the manuscript.

\end{document}